\documentclass[12pt]{article}

\usepackage{amsmath}
\usepackage{amssymb}
\usepackage{latexsym}

\newtheorem{teor}{Theorem}[section]
\newtheorem{lema}[teor]{Lemma}
\newtheorem{cor}[teor]{Corollary}
\newtheorem{obs}[teor]{Remark}
\newtheorem{defin}[teor]{Definition}
\newtheorem{exem}[teor]{Example}
\newtheorem{algor}[teor]{Algorithm}
\newtheorem{prop}[teor]{Proposition}

\newfont{\Mb}{msbm10}
\newcommand{\C}{\mbox{\Mb\symbol{67}}}

\newcommand{\Q}{\mbox{\Mb\symbol{81}}}

\newcommand{\ord}{\mathop{\rm ord}\nolimits}

\newcommand{\dv}{\mathbf{div}}

\begin{document}
\setcounter{equation}{0}
\setcounter{figure}{0}
\setcounter{table}{0}
\hspace\parindent
\thispagestyle{empty}

\begin{center}
{\LARGE \bf Darboux integrating factors from below:}\\[2mm]
{\LARGE \bf the linear relation of a planar vector field}\\[2mm]
{\LARGE \bf as a residual scheme}
\end{center}

\bigskip

\begin{center}
{\large
$^a$L.G.S. Duarte, $^a$I.M. Fagundes, $^a$S. Martins and $^{a,*}$L.A.C.P. da Mota
\footnote{$^*$Corresponding author: lacpdamota@gmail.com. E-mails:
lgsduarte@gmail.com, isabellyfagundes264@gmail.com,
samuelmartins.080815@gmail.com and lacpdamota@gmail.com}
}
\end{center}

\bigskip
\centerline{\it $^a$ Universidade do Estado do Rio de Janeiro,}
\centerline{\it Instituto de F\'{\i}sica, Depto. de F\'{\i}sica Te\'orica,}
\centerline{\it 20559-900 Rio de Janeiro -- RJ, Brazil}

\bigskip\bigskip

\abstract{For a planar polynomial vector field $D_0=N_0\partial_x+M_0\partial_y$
with a Darbouxian integrating factor, the method of Duarte and da Mota
(J. Differential Equations 300, 2021) introduces an associated field $D_1$ and
a polynomial ${\cal I}$ through the linear relation
$M_0N_1-M_1N_0={\cal I}\,\dv(D_0)$. We study this relation on its own, degree by
degree. Its solution space in degree $m$ is the space of plane curves of degree
$m$ through a zero-dimensional subscheme $Z'$ of $\mathbb{P}^2$, the residual,
with respect to the divergence, of the complete intersection of the homogenised
components of the field; its dimension is a Hilbert function, and liaison gives
a complementary count. Every polynomial inverse integrating factor lies in it,
the curves of a Darboux integrating factor contain $Z'$, and an exponential
factor delays them by a computable amount. Using an index formula of Brunella we
compute the length of $Z'$ absorbed by a smooth invariant curve, and we show
that the affine part of $Z'$ lies on the curves of any Darboux integrating
factor. For logarithmic fields with a unique curve of maximal degree the first
non-zero space is one-dimensional and spanned by the product of the other
curves. These results give a procedure based on linear algebra in increasing
degree, a small extraction step and exact certification. On the eight benchmark
fields of the 2021 paper whose integrating factor involves invariant curves it
finds them in degrees between $2$ and $11$, in seconds except for one field that
needs two minutes, and it is complementary to the extactic algorithm of
Ch\`eze and Combot. We also show that ${\cal I}$ satisfies two cofactor
prescriptions, one of which places it out of reach of the linear
Prelle--Singer method.}

\bigskip



\newpage

\section*{Introduction}

Let
\begin{equation}
\label{sd2}
\dot x = N_0(x,y), \qquad \dot y = M_0(x,y),
\end{equation}
be a planar polynomial system with $M_0,N_0\in\C[x,y]$ coprime, of degree
$d=\max(\deg M_0,\deg N_0)$, and $D_0\equiv N_0\,\partial_x+M_0\,\partial_y$.
Within the Darboux--Prelle--Singer approach \cite{Dar,PrSi,Sin,Chr} the
expensive step is the computation of the Darboux polynomials that enter an
integrating factor. In \cite{Nosjde2021} two of us introduced a second
polynomial field $D_1=N_1\partial_x+M_1\partial_y$, defined by $D_1(R_0)=0$
where $R_0$ is a Darbouxian integrating factor of $D_0$, and the polynomial
$$
{\cal I}=\frac{M_0N_1-M_1N_0}{\dv(D_0)} ,
$$
which in the regular case is the square-free product of the Darboux
polynomials occurring in $R_0$; we call it the {\em associated polynomial}. The
relation $M_0N_1-M_1N_0={\cal I}\,\dv(D_0)$ is linear in the coefficients of
$(N_1,M_1,{\cal I})$, and in \cite{Nosjde2021} it was used, at the degree of
${\cal I}$, to reduce the number of unknowns of a quadratic system. Its rational
form, $\Omega(D_0)=-\dv(D_0)$ for the logarithmic derivative $\Omega$ of an
integrating factor, is classical, and appears for instance in the work of
Ch\`eze and Combot \cite{ChCo} on symbolic first integrals, which, like the
earlier algorithms of \cite{BCCW} for rational first integrals and Darboux
polynomials, replaces quadratic systems by linear algebra.

This paper is about what the linear relation says on its own. Denote by $V_m$
the set of polynomials ${\cal I}$ of degree at most $m$ for which it has a
solution with $\deg N_1,\deg M_1\le m-1$. Our results are the following.
\begin{itemize}
\item $V_m$ is the space of plane curves of degree $m$ through a fixed
zero-dimensional subscheme $Z'$ of $\mathbb{P}^2$: the residual, with respect to
the divergence $T$, of the complete intersection $Z$ of the homogenised
components $M_0$, $N_0$ (Theorem \ref{thmres}). Its affine part is defined by
$(N_0,M_0):T$; it coincides with the singular scheme at the singular points of
non-zero divergence and is smaller at the others. That an inverse integrating
factor vanishes at the singular points of non-zero divergence is elementary
(cf. \cite{CGGL,GaGr}); the theorem accounts in addition for multiplicities and
for the points at infinity. Hence $\dim V_m=\binom{m+2}{2}-h_{Z'}(m)$, every
polynomial inverse integrating factor of degree $m$ lies in $V_m$, and liaison
gives an exact formula (Remark \ref{trivrem}).
\item If $\prod_i f_i^{\alpha_i}$ is an integrating factor, with arbitrary
complex exponents, then $\prod_if_i\in V_m$ for $m=\sum_i\deg f_i$, so the curves
of a Darboux integrating factor contain $Z'$ (Proposition \ref{prodprop}); with an
exponential factor $\exp(A/B)$ the degree rises by at most
$\max(0,\deg A-\deg B)$ (Proposition \ref{expprop}). A curve $C$ that absorbs a
part of length $\ell$ of $Z'$ has a multiple in $V_m$ as soon as
$\binom{m-\deg C+2}{2}>c-\ell$, $c$ the length of $Z'$ (Proposition
\ref{absprop}).
\item By the index formula of Brunella \cite{Bru}, the length absorbed by a
smooth invariant curve of degree $n$ is $n(d+2-n)-\iota_C-\lambda_C+\ell^\infty$,
where $\iota_C$ is the index at infinity, $\lambda_C$ the loss at singular points
of zero divergence on $C$ and $\ell^\infty$ the absorbed part at infinity
(Theorem \ref{thmA}). For the curves of an integrating factor the non-degenerate singular points of
zero divergence lie only at mutual intersections with equal exponents, at nodes
of a single curve, and on the curves of the exponential factor (Proposition
\ref{propB}).
In the generic case $\iota_C=n$, $\lambda_C=0$, the absorbed length is at least
$n(d+1-n)$; but on our examples $\iota_C$ is usually larger, and the theorem
does not by itself explain the different behaviour of integrable and
non-integrable fields, which on our random fields goes with the length $c$
of $Z'$. Its affine part is explained by Corollary \ref{corsupp}: for a field
with a Darboux integrating factor, $Z'_{\rm aff}$ lies on the curves of the
integrating factor, so the singular points off them do not count in $c$
(Remark \ref{dicho}).
\item For logarithmic fields $P\sum_i\lambda_i\,df_i/f_i$ with distinct residues,
curves in general position and a unique curve of maximal degree, the first
non-zero $V_m$ occurs at $m_*=\sum_i\deg f_i-\max_i\deg f_i$ and is spanned by
the product of the other curves (Theorem \ref{recthm}); with a tie in the
maximal degree it has dimension at least two, which explains which fields of
family (G) need the extraction step (Remark \ref{tierem}). The linear relation
is the equation of first-order unfoldings, and the affine part of $Z'$ is that
of the Kupka scheme of \cite{MMQ}; Theorem \ref{thmres} concerns the affine-degree
filtration, which differs from the projective grading at infinity (Remark
\ref{kupkarem}).
\item ${\cal I}$ satisfies two cofactor prescriptions: with respect to $D_1$ it
is a polynomial inverse integrating factor, with respect to $D_0$ its cofactor is
$\dv(D_0)$ only when $R_0{\cal I}$ is a Darboux first integral, so that the
linear Prelle--Singer method \cite{LPS} cannot produce it in the
non-elementary case (Section \ref{cofD0}).
\item These facts give a procedure that uses linear algebra in increasing
degree, a small extraction step and exact certification (Section
\ref{procsec}). We test it on the benchmarks of \cite{Nosjde2021}, on four
families of random fields, and against the algorithm of \cite{ChCo}
(Section \ref{expsec}).
\end{itemize}
Sections \ref{prelim} and \ref{cofD0}, Section \ref{uniq} and Appendix
\ref{frobsec} develop material that we first circulated as a note accompanying
\cite{SCoPe}; Sections \ref{ressec}, \ref{abssec}, \ref{procsec} and
\ref{expsec} are new.

\section{Preliminaries}
\label{prelim}

If (\ref{sd2}) has an elementary first integral then \cite{PrSi} the $1$-form
$M_0\,dx-N_0\,dy$ has an integrating factor $R=\prod_i {p_i}^{n_i}$ with $p_i$
irreducible polynomials and $n_i \in \mathbb{Q}$; if it has a Liouvillian first
integral then \cite{Sin,Chr,Nosjpa2002-2} it has an integrating factor
$R_0=\exp(A/B)\prod_i{p_i}^{n_i}$, and $B$ and the $p_i$ are Darboux polynomials
of $D_0$. With $q_i$ the cofactor of $p_i$ and $L\equiv D_0(A/B)$, the
integrating-factor condition $D_0(R_0)+\dv(D_0)R_0=0$ reads
\begin{equation}
\label{pscond}
\sum_i n_i\,q_i + L + \dv(D_0) = 0 ,
\end{equation}
where $\dv(D_0)\equiv N_{0x}+M_{0y}$. The product of two Darboux polynomials is a
Darboux polynomial whose cofactor is the sum of the cofactors, and every
irreducible factor of a Darboux polynomial is itself one. A {\em Darboux first
integral} is a non-constant first integral of the form
$\exp(A/B)\prod_ip_i^{\,n_i}$, with complex exponents.

Following \cite{Nosjde2021}, the {\em associated field}
$D_1=N_1\,\partial_x+M_1\,\partial_y$ is a polynomial field with $D_1(R_0)=0$,
normalised here so that $(N_1,M_1)$ is primitive, and ${\cal I}$ is defined by
\begin{equation}
\label{elim}
M_0N_1-M_1N_0={\cal I}\,\dv(D_0).
\end{equation}
We also use the lifted derivation
$\tilde{D_0}\equiv D_0-z\,\dv(D_0)\,\partial_z$ on $\C[x,y,z]$, which
annihilates $z/R_0$; as in \cite{LPS}, $V$ is an inverse integrating factor of
$D_0$ if and only if $\tilde{D_0}(zV)=0$, i.e. $D_0(V)=\dv(D_0)\,V$. The
$LPS$ prescription is $q=\dv(D_0)$ in $D_0(p)=q\,p$ \cite{LPS,SCoPe}.

\section{The structure of ${\cal I}$}
\label{cofI}

The polynomial ${\cal I}$ carries {\em two} cofactor prescriptions, one with
respect to $D_1$ and one with respect to $D_0$, and only the first of them is of
the $LPS$ shape. We begin by recording what ${\cal I}$ is, independently of
$D_0$.

\begin{lema}
\label{Idenom}
Write $d\log R_0 = (\alpha\,dx+\beta\,dy)/\gamma$ with
$\alpha,\beta,\gamma \in \C[x,y]$ and $\gcd(\alpha,\beta,\gamma)=1$, and
put
$g \equiv \gcd(\alpha,\beta)$. Then, up to a non-zero constant,
$$
N_1 = -\beta/g, \qquad M_1 = \alpha/g, \qquad {\cal I} = \gamma/g .
$$
In particular ${\cal I}$ is a {\em polynomial} if and only if $g$ is a constant;
and in that case its irreducible factors are exactly the $p_i$ with $n_i \ne 0$
together with the irreducible factors of $B$, a factor $p_i$ of $B$ occurring
with multiplicity $1+\ord_{p_i}(B)$ and the remaining ones with multiplicity
one.
\end{lema}

\noindent
{\bf Proof:} Put $U \equiv (\log R_0)_x$ and $V \equiv (\log R_0)_y$. The
condition $D_1(R_0)=0$ says $N_1U+M_1V=0$, so $(N_1,M_1)=\lambda\,(-V,U)$ for
some rational $\lambda$, and then
$$
M_0N_1-M_1N_0 \;=\; -\lambda\,(N_0U+M_0V) \;=\; -\lambda\,\frac{D_0(R_0)}{R_0}
\;=\; \lambda\,\dv(D_0),
$$
by the definition of an integrating factor; comparing with
$M_0N_1-M_1N_0={\cal I}\,\dv(D_0)$ gives $\lambda={\cal I}$. The pair
$(N_1,M_1)$ is by definition the primitive polynomial vector proportional to
$(-V,U)=(-\beta,\alpha)/\gamma$, which is $(-\beta,\alpha)/g$; since
$\gcd(\alpha,\beta,\gamma)=1$ forces $\gcd(g,\gamma)=1$, the proportionality
factor is $\gamma/g$ and this is a polynomial exactly when $g$ is a constant.
For the last assertion, with $R_0=\exp(A/B)\prod_i p_i^{\,n_i}$ one has
$$
d\log R_0 \;=\; \frac{(B\,dA-A\,dB)\prod_ip_i \;+\;
B^2\sum_i n_i\,(dp_i)\prod_{j\ne i}p_j}{B^2\prod_ip_i},
$$
and, since $\gcd(\alpha,\beta,\gamma)=1$ and $\gcd(g,\gamma)=1$, the
multiplicity of an irreducible $p$ in ${\cal I}=\gamma/g$ is the order of the
pole of $d\log R_0$ along $p=0$. Writing $d\log R_0=d(A/B)+\sum_in_i\,dp_i/p_i$
with $\gcd(A,B)=1$, the logarithmic terms have poles of order at most one, while
$d(A/B)$ has a pole of order exactly $1+e$ along a factor $p$ of $B$ of
multiplicity $e$; this gives the multiplicities stated. $\,\,\,\Box$

\begin{obs}
\label{Inotpoly}
The case $g \ne$ const does occur: it is exactly the situation in which
the construction of \cite{Nosjde2021} falls outside its own scope, since there
${\cal I}$ is a genuine rational function and the elimination
$M_0N_1-M_1N_0={\cal I}\,\dv(D_0)$ no longer has a polynomial right-hand side.
Example 11 of \cite{Nosjde2021} is of this kind, and Remark \ref{expcases}
identifies it; so is Example \ref{exB} below. (An integrating factor depending on a
single linear form does not by itself force this: for $x\partial_x+y\partial_y$
and $R_0=x^{-2}$ one has $g$ constant and ${\cal I}=x$.)
\end{obs}

\begin{exem}
\label{exmult}
Multiplicities above one do occur. For $R_0=\exp(x/y)\,y^{\,n}$ one finds
$d\log R_0=(y\,dx+(ny-x)\,dy)/y^2$, so ${\cal I}=y^2$ and
$D_1=(x-ny)\partial_x+y\,\partial_y$, whereas the only invariant curve involved
is $y$. This is the case $B=y$ of Lemma \ref{Idenom}.
\end{exem}

\begin{prop}
\label{IisIIFofD1}
${\cal I}$ is a polynomial inverse integrating factor of $D_1$, that is
$$
D_1({\cal I}) \;=\; \dv(D_1)\,{\cal I} .
$$
\end{prop}

\noindent
{\bf Proof:} By Lemma \ref{Idenom} the $1$-form
$\omega \equiv ({M_1}\,dx-{N_1}\,dy)/{\cal I}$ equals $d\log R_0$ and is
therefore closed. Writing out
$\partial_y\!\left(M_1/{\cal I}\right)+\partial_x\!\left(N_1/{\cal I}\right)=0$,
$$
\frac{M_{1y}{\cal I}-M_1{\cal I}_y}{{\cal I}^2}
+\frac{N_{1x}{\cal I}-N_1{\cal I}_x}{{\cal I}^2}=0
\;\Longleftrightarrow\;
{\cal I}\,(N_{1x}+M_{1y}) = N_1{\cal I}_x+M_1{\cal I}_y ,
$$
which is the assertion. $\,\,\,\Box$

\begin{obs}
\label{completeness}
The converse holds as well and is what makes Proposition \ref{IisIIFofD1}
useful rather than merely true. The relation
$M_0N_1-M_1N_0={\cal I}\,\dv(D_0)$ alone is a {\em necessary} condition on the
triple $(N_1,M_1,{\cal I})$ and leaves a positive-dimensional family of
solutions; adding $D_1({\cal I})=\dv(D_1){\cal I}$ makes $\omega$ closed, hence
locally exact, and $R_0 \equiv \exp\int\omega$ is then an integrating factor of
$D_0$ annihilated by $D_1$, of Darboux form because the partial fraction
decomposition of $\omega$ has poles only along the factors of ${\cal I}$. The
two conditions together are thus {\em equivalent} to the defining property of
$D_1$, and the second one is exactly what the linear elimination omits. In the
language of this paper it is the $LPS$ prescription $q=\dv$, applied not to
$D_0$ but to $D_1$.
\end{obs}

\begin{obs}
\label{darbvselem}
Throughout what follows the hypothesis is the absence of a {\em Darboux} first
integral, because that is what the proofs consume. A Darboux first integral
$\exp(A/B)\prod_ip_i^{\,n_i}$ is elementary, so a field whose Liouvillian first
integral is not elementary satisfies the hypothesis. The converse does not hold
in general: by \cite{PrSi} an elementary first integral gives one of Darboux
form only over a finite algebraic extension of $\C(x,y)$. In the absence of a
rational first integral, \cite[Theorem~2]{CLPW} shows that an elementary first
integral $v+\sum_ic_i\log u_i$ already implies a Darboux one as soon as some $u_i$
has non-constant norm or $v$ has non-constant trace, and \cite[Section~4]{CLPW}
studies the remaining, exceptional, cases; for instance the field
$\dot x=1-x^2$, $\dot y=1-x^2-xy$ has an elementary first integral and no Darboux
first integral \cite[Example~2]{CLPW}. Such fields also satisfy the hypothesis.
For that field the integrating factor $(x^2-1)^{-3/2}$ gives, by Lemma
\ref{Idenom}, ${\cal I}=(x^2-1)/x$ up to a constant, which is not a polynomial
(Remark \ref{Inotpoly}).
\end{obs}

\section{The linear relation as a residual scheme}
\label{ressec}

\begin{defin}
\label{defVm}
For $m\ge1$ let $E_m$ be the space of triples $(N_1,M_1,{\cal I})$ of
polynomials with $\deg N_1,\deg M_1\le m-1$ and $\deg{\cal I}\le m$ such that
\begin{equation}
\label{elimm}
M_0N_1-M_1N_0={\cal I}\,\dv(D_0),
\end{equation}
and let $V_m\subseteq\C[x,y]_{\le m}$ be its projection on the last
component. We write $T\equiv\dv(D_0)$, assume $T\not\equiv0$ (otherwise $D_0$ is
Hamiltonian and ${\cal I}$ plays no role), and put $d_T\equiv\deg T\le d-1$.
\end{defin}

The relation (\ref{elimm}) is (\ref{elim}) without the requirement that
$D_1$ annihilate an integrating factor; Remark \ref{completeness} says that this
requirement is exactly the condition $D_1({\cal I})=\dv(D_1){\cal I}$, which we
do {\em not} impose. $V_m$ is therefore a linear relaxation. It contains the
associated polynomial, in degree $\deg{\cal I}$ when $R_0$ has no exponential
factor and in a somewhat higher degree in general (Propositions \ref{prodprop}
and \ref{expprop}), and it contains more:

\begin{obs}
\label{iifinV}
If $V$ is a polynomial inverse integrating factor of $D_0$ of degree $m$, then
$V\in V_m$: take $N_1=V_y$, $M_1=-V_x$, so that
$M_0N_1-M_1N_0=D_0(V)=\dv(D_0)\,V$. The search for polynomial inverse
integrating factors of fixed degree is itself a linear problem \cite{GaGr};
(\ref{elimm}) relaxes it by letting $(N_1,M_1)$ range over all pairs instead of
Hamiltonian ones.
\end{obs}

To describe $V_m$, homogenise. Let $F=z^dM_0(x/z,y/z)$, $G=z^dN_0(x/z,y/z)$ and
$\hat T=z^{d_T}T(x/z,y/z)$ be the homogenisations of $M_0$, $N_0$ and $T$ in
$\C[x,y,z]$, and put
$$
W \;\equiv\; z^{\,d-1-d_T}\,\hat T \qquad (\deg W=d-1) .
$$
For a polynomial $U$ of degree at most $m$ write
$U^{(m)}\equiv z^mU(x/z,y/z)$.

\begin{teor}
\label{thmres}
$F$ and $G$ have no common factor, so the ideal $(F,G)$ defines a
zero-dimensional subscheme $Z\subset\mathbb{P}^2$ of length $d^2$: its affine
part is the scheme of singular points of $D_0$, and its points at infinity are the
common zeros of the leading forms of $M_0$ and $N_0$ (so that this part depends
on the affine chart; it is not the singular scheme of the foliation of
$\mathbb{P}^2$ defined by $D_0$). Let $J\equiv(F,G):W$ and let $Z'\subseteq Z$
be the subscheme it defines, of length $c$. Then $U\mapsto U^{(m)}$ is an
isomorphism of $V_m$ onto the homogeneous component $J_m$; that is, $V_m$ is
the space of curves of degree $m$ that contain $Z'$. Consequently
$$
\dim V_m=\binom{m+2}{2}-h_{Z'}(m),
$$
where $h_{Z'}$ is the Hilbert function of $Z'$; it satisfies $h_{Z'}(m)\le c$
for all $m$, with equality for all large $m$.
\end{teor}

\noindent
{\bf Proof:} A common factor of $F$ and $G$ is either $z$ or dehomogenises to a
common factor of $M_0$ and $N_0$. The second is excluded by hypothesis, and $z$
cannot divide both because one of $M_0,N_0$ has degree $d$. Hence $F,G$ is a
regular sequence, $(F,G)$ is unmixed of dimension one in $\C[x,y,z]$ and
saturated, and by B\'ezout $Z$ has length $d^2$. Since every associated prime
of $(F,G):W$ is an associated prime of $(F,G)$, the ideal $J$ is again
saturated, so it is the full ideal of $Z'$ and $J_m=H^0(\mathbb{P}^2,
{\cal I}_{Z'}(m))$.

Let $(N_1,M_1,U)\in E_m$. Homogenising (\ref{elimm}) in degree $m+d-1$ gives
$$
F\,N_1^{(m-1)}-G\,M_1^{(m-1)} \;=\; W\,U^{(m)} ,
$$
because both sides are homogeneous of degree $m+d-1$ and coincide at $z=1$.
Hence $W\,U^{(m)}\in(F,G)$, that is $U^{(m)}\in J_m$. Conversely, if
$U^{(m)}\in J_m$ then $W\,U^{(m)}=F\,a+G\,b$ with $a,b$ homogeneous of degree
$m-1$, and setting $z=1$ gives (\ref{elimm}) with $N_1=a(x,y,1)$ and
$M_1=-b(x,y,1)$, of degree at most $m-1$. The map is injective because $U$ is
recovered from $U^{(m)}$ by $z=1$. The statements on the Hilbert function are
standard for zero-dimensional schemes. $\,\,\,\Box$

\begin{obs}
\label{whatisZp}
At an affine singular point $p$ with $T(p)\ne0$, $W$ is a unit in the local
ring and $Z'$ coincides with $Z$ near $p$; we call such points {\em strong}, and
the affine singular points with $T(p)=0$ {\em weak} (cf. \cite{GaGr}). At an affine singular point with $T(p)=0$, $Z'$ is
strictly smaller than $Z$, and it is empty there if $p$ is a simple zero of the
field. At infinity, $Z'$ is smaller than $Z$ at every point when $d_T<d-1$, and
otherwise wherever $\hat T$ vanishes. Since $Z$ is a complete intersection, hence
Gorenstein, ${\rm len}(Z:W)={\rm len}(Z)-{\rm len}(Z\cap\{W=0\})$, that is
$c=d^2-{\rm len}(Z\cap\{W=0\})$. In particular every $U\in V_m$ vanishes at
every strong affine singular point, which for $U$ an inverse integrating factor
is the elementary fact recalled in the introduction; but Theorem \ref{thmres}
says more, since it accounts for multiplicities and for the points at infinity.
On the benchmarks of Section \ref{expsec} the share of $Z'$ at infinity ranges
from nothing (example 10) to most of it (examples 1, 3, 5, 7 and 11; Table
\ref{tablen}).
\end{obs}

\begin{obs}
\label{kupkarem}
With $\omega_0=M_0\,dx-N_0\,dy$ and $\omega_1=M_1\,dx-N_1\,dy$, the $1$-forms
dual to $D_0$ and $D_1$, one has $d\omega_0=-T\,dx\wedge dy$ and
$\omega_0\wedge\omega_1=-(M_0N_1-M_1N_0)\,dx\wedge dy$, so the linear relation
(\ref{elimm}) of \cite{Nosjde2021} reads ${\cal I}\,d\omega_0=\omega_0\wedge\omega_1$.
This is the equation of the first-order unfoldings of the foliation defined by
$\omega_0$, with ${\cal I}$ in the role of the unfolding function. For
projective codimension-one foliations, Massri, Molinuevo and Quallbrunn
\cite{MMQ} study the ideal $I(\omega)$ of such functions, graded by the
homogeneous degree of a projective $1$-form $\omega$ on $\C^3$, and show that on
$\mathbb{P}^2$ it coincides with the ideal of the Kupka scheme,
$K(\omega)=(J(\omega)\,\Omega^2:d\omega)$, $J(\omega)$ being the ideal of the
coefficients of $\omega$ \cite[Lemma~4.14]{MMQ}. In the affine chart $K$ is
$(N_0,M_0):T$, so the affine part of $Z'$ is the affine part of the Kupka scheme
of the foliation.

The two constructions differ at infinity, and Theorem \ref{thmres} is not a
restatement of \cite[Lemma~4.14]{MMQ}. Here $V_m$ is filtered by the {\em
affine} degree, with the bounds $\deg{\cal I}\le m$ and $\deg N_1,\deg M_1\le m-1$
of the ansatz of \cite{Nosjde2021}, and Theorem \ref{thmres} identifies each
$V_m$ with the degree-$m$ part of the explicit ideal $(F,G):W$. For the
projectivised form $\Omega=zF\,dx-zG\,dy+(yG-xF)\,dz$ we computed both ideals in
{\sc Singular} on the benchmarks 0, 7, 8, 10, 11 of Table \ref{tablen} and on
five random fields of Section \ref{randsec}: their affine parts coincide in every
case, as they must, while their Hilbert functions and their lengths differ in
every case ($21$ and $26$ for example 0, $3$ and $6$ for example 10, $25$ and
$32$ for (P)1). We use the unfolding and Kupka language only for orientation;
what the procedure needs is the identification of the filtered pieces $V_m$,
and what Sections \ref{abssec}--\ref{procsec} add is the relation of $Z'$ with
the integrating factors of the field.
\end{obs}

\begin{cor}
\label{threshold}
Let $m_{\rm gen}(c)$ be the least $m$ with $\binom{m+2}{2}>c$. Then
$V_m\ne\{0\}$ for every $m\ge m_{\rm gen}(c)$. If $Z'$ imposes independent
conditions on curves of degree $m<m_{\rm gen}(c)$, then $V_m=\{0\}$.
\end{cor}

\noindent
{\bf Proof:} $\dim V_m\ge\binom{m+2}{2}-c$ by Theorem \ref{thmres}, and
independence means $h_{Z'}(m)=\min\big(c,\binom{m+2}{2}\big)$. $\,\,\,\Box$

\medskip

A non-zero $V_m$ with $m\ge m_{\rm gen}(c)$ therefore carries no information by
itself. Below the threshold, a non-zero $V_m$ signals that $Z'$ fails to impose
independent conditions in degree $m$. The next section shows how invariant curves
make it fail; they are not the only possible cause (Remark \ref{noninvrem}).

\begin{obs}
\label{trivrem}
Two refinements. First, $(F,G)\subseteq J$, so $V_m$ always contains the
{\em trivial part} $\{uM_0+vN_0:\deg u,\deg v\le m-d\}$, of dimension
$\dim(F,G)_m$; it carries no information and the procedure of Section
\ref{procsec} works modulo it. Second, $Z'$ and the residual $Z''\subseteq Z$
defined by $(F,G):J$ -- that is, $Z''=Z\cap\{W=0\}$ -- of length $d^2-c$,
are linked by the complete intersection $Z$ of type $(d,d)$, and the
Cayley--Bacharach theorem \cite[Theorem CB7]{EGH} gives the exact count
$$
\dim V_m=\dim(F,G)_m+(d^2-c)-h_{Z''}(2d-3-m),
$$
which we have checked on four of the benchmarks. Thus $V_m$ exceeds its trivial part
exactly by the failure of $Z''$ to impose independent conditions in the
complementary degree $2d-3-m$.
\end{obs}

\section{Invariant curves and the residual scheme}
\label{abssec}

\begin{prop}
\label{prodprop}
Let $f_1,\dots,f_r$ be Darboux polynomials of $D_0$, with cofactors $q_i$, and
$\alpha_1,\dots,\alpha_r\in\C\setminus\{0\}$ such that
$R=\prod_if_i^{\alpha_i}$ is an integrating factor. Then
$\prod_if_i\in V_m$ for $m=\sum_i\deg f_i$; equivalently, the curve
$\prod_i\hat f_i=0$ contains $Z'$.
\end{prop}

\noindent
{\bf Proof:} The integrating factor condition reads $\sum_i\alpha_iq_i=-T$.
Put $P=\prod_if_i$ and $P_i=\prod_{j\ne i}f_j$. Then
$$
\begin{aligned}
P\,T&=-\sum_i\alpha_iP_i\,f_iq_i=-\sum_i\alpha_iP_i\,(N_0f_{i,x}+M_0f_{i,y})\\
&= M_0\Big(-\sum_i\alpha_iP_if_{i,y}\Big)-\Big(\sum_i\alpha_iP_if_{i,x}\Big)N_0,
\end{aligned}
$$
which is (\ref{elimm}) with $N_1=-\sum_i\alpha_iP_if_{i,y}$ and
$M_1=\sum_i\alpha_iP_if_{i,x}$, both of degree at most $m-1$. $\,\,\,\Box$

\medskip

The exponents play no role, and need not be rational: no polynomial inverse
integrating factor need exist, and yet $\prod_if_i$ lies in $V_m$ for
$m=\sum_i\deg f_i$. With an exponential factor the degree may have to be
raised:

\begin{prop}
\label{expprop}
Let $R_0=\exp(A/B)\prod_ip_i^{\,n_i}$ be an integrating factor as in Section
\ref{prelim}, with ${\cal I}$ a polynomial (Lemma \ref{Idenom}). Then
${\cal I}\in V_m$ for $m=\deg{\cal I}+\max(0,\deg A-\deg B)$.
\end{prop}

\noindent
{\bf Proof:} By Lemma \ref{Idenom}, $(N_1,M_1,{\cal I})=(-\beta,\alpha,\gamma)/g$
satisfies (\ref{elimm}), where $(\alpha\,dx+\beta\,dy)/\gamma$ is the expression
of $d\log R_0$ displayed in its proof, with numerator of degree at most
$\deg A+\deg B-1+\sum_i\deg p_i$ and denominator $B^2\prod_ip_i$ before common
factors are cancelled ($\gcd(A,B)=1$); cancelling lowers both degrees by the same
amount. Hence
$\deg N_1,\deg M_1\le\deg{\cal I}-1+\max(0,\deg A-\deg B)$. $\,\,\,\Box$

\medskip

On the benchmarks of \cite{Nosjde2021} the exponential factors are
$\exp(1/B)$, and ${\cal I}\in V_{\deg{\cal I}}$. For the Bernoulli field of
Example \ref{exBern}, where $R_0=e^{-x^2}/(x^2y^2)$, one has ${\cal I}=xy$ and
${\cal I}\in V_4\setminus V_3$; for the analogous fields with $e^{-x^3}$ and
$e^{-x^4}$, $xy$ first lies in $V_5$, below the bound $6$ in the second case,
since $(N_1,M_1)$ may be lowered in degree by adding multiples of $(N_0,M_0)$.

The next statement is pure algebra: it does not use invariance.

\begin{prop}
\label{absprop}
Let $f$ be a polynomial of degree $n$ and let $J_f\equiv J:\hat f$, defining the
residual $Z'_f\subseteq Z'$ of $Z'$ with respect to the curve $C=\{\hat f=0\}$.
Put $\ell_f\equiv c-{\rm len}(Z'_f)={\rm len}(Z'\cap C)$, the part of $Z'$
{\em absorbed} by $C$. Then, for $u$ of degree at most $s$,
$$
f\,u\in V_{n+s} \iff u^{(s)}\in (J_f)_{s} ,
$$
so that $\dim\big(V_{n+s}\cap f\,\C[x,y]_{\le s}\big)\ge\binom{s+2}{2}-(c-\ell_f)$.
In particular a multiple of $f$ lies in $V_{n+m_{\rm gen}(c-\ell_f)}$, and
$f\in V_n$ when $\ell_f=c$.
\end{prop}

\noindent
{\bf Proof:} $(fu)^{(n+s)}=\hat f\,u^{(s)}$, so by Theorem \ref{thmres}
$fu\in V_{n+s}$ if and only if $\hat f\,u^{(s)}\in J$, that is
$u^{(s)}\in J:\hat f$. The colon of a saturated ideal by a form is saturated,
so $J_f$ is the ideal of $Z'_f$; the exact sequence
$0\to{\cal O}/(J:\hat f)\to{\cal O}/J\to{\cal O}/(J+(\hat f))\to0$ gives
$\ell_f={\rm len}(Z'\cap C)$, and the dimension bound is Theorem \ref{thmres}
applied to $Z'_f$. $\,\,\,\Box$

\medskip

An arbitrary curve need not absorb anything, and non-invariant curves do occur
in some $V_m$ (Remark \ref{noninvrem}). For invariant curves the absorbed length
can be computed from an index formula. We assume that the line at infinity
$L_\infty$ is invariant, that is $xM_0^{(d)}-yN_0^{(d)}\not\equiv0$ for the
homogeneous parts of degree $d$, so that the foliation ${\cal F}$ of
$\mathbb{P}^2$ defined by $D_0$ has degree $d$ \cite{Bru}. For an
${\cal F}$-invariant curve $C$ and $p\in C$ we write $\zeta_p(C)$ for Brunella's
index $Z({\cal F},C,p)$ \cite[Ch.~2]{Bru}: if $\omega$ is a local $1$-form
defining ${\cal F}$ and $f$ a local reduced equation of $C$, write
$g\,\omega=h\,df+f\eta$ with $h$, $f$ coprime; then $\zeta_p(C)$ is the
vanishing order of $(h/g)|_C$ at $p$, and $\zeta_p(C)\ge1$ at singular points
of ${\cal F}$ on $C$.

\begin{lema}
\label{loclemma}
Let $f$ be a reduced Darboux polynomial and $p$ an affine singular point of $D_0$
at which $C=\{f=0\}$ is smooth. Then
$\dim_{\C}{\cal O}_p/(N_0,M_0,f)=\zeta_p(C)$.
\end{lema}

\noindent
{\bf Proof:} Choose local coordinates with $f=y$, so that invariance gives
$M_0=y\,m$. The $1$-form $\omega=M_0\,dx-N_0\,dy$ defines ${\cal F}$ near $p$
(it is saturated because $\gcd(M_0,N_0)=1$), and $\omega=-N_0\,df+f\,(m\,dx)$, so
with $g=1$ one has $h=-N_0$ and $\zeta_p(C)$ is the vanishing order of
$N_0(x,0)$ at $p$. On the other hand
$\dim{\cal O}_p/(N_0,M_0,y)=\dim{\cal O}_p/(N_0,y)$, which is the same
order. $\,\,\,\Box$

\begin{teor}
\label{thmA}
Assume $L_\infty$ is invariant and let $C=\{f=0\}$ be an irreducible invariant
curve of degree $n$, smooth in $\mathbb{P}^2$. Put
$$
\iota_C\equiv\sum_{p\in C\cap L_\infty}\zeta_p(C) ,\qquad
\lambda_C\equiv\sum_{p\ {\rm weak},\ p\in C}\Big({\rm len}_p(Z\cap C)-{\rm len}_p(Z'\cap C)\Big),
$$
and let $\ell_f^\infty$ be the part of $\ell_f={\rm len}(Z'\cap C)$ supported
on $L_\infty$. Then
$$
\ell_f \;=\; n(d+2-n)-\iota_C-\lambda_C+\ell_f^\infty .
$$
Here $\iota_C\ge\#(C\cap L_\infty)$, which is $n$ when $C$ meets $L_\infty$
transversally; $\iota_C=n$ when moreover the restriction of ${\cal F}$ to $C$
vanishes to first order at those points; and
$0\le\lambda_C\le\sum_{p\ {\rm weak},\,p\in C}\zeta_p(C)$.
\end{teor}

\noindent
{\bf Proof:} For an invariant curve, $K_{\cal F}\cdot C=-\chi(C)+\sum_{p\in C}
\zeta_p(C)$, with $\chi(C)=-K_{\mathbb{P}^2}\cdot C-C^2$ \cite[Ch.~2, Prop.~3]{Bru};
here $\chi(C)=3n-n^2$, and $K_{\cal F}={\cal O}(d-1)$ for a foliation of degree
$d$ of $\mathbb{P}^2$ \cite{Bru}. Hence $\sum_{p\in C}\zeta_p(C)=n(d+2-n)$, whose
affine part is $n(d+2-n)-\iota_C$. By Lemma \ref{loclemma} the affine part equals
${\rm len}(Z_{\rm aff}\cap C)$. At strong points $Z'$ and $Z$ coincide locally; at
weak points the difference is $\lambda_C$ by definition, and
${\rm len}_p(Z\cap C)=\zeta_p(C)$ bounds it. Adding the part at infinity gives
the identity. Two distinct invariant curves cannot meet at a regular point of
${\cal F}$, and $\zeta_p(C)\ge1$ at a singular point; hence
$\iota_C\ge\#(C\cap L_\infty)$. $\,\,\,\Box$

\medskip

When $\iota_C=n$ and $\lambda_C=0$ the theorem gives $\ell_f\ge n(d+1-n)$, which
exceeds the $\binom{n+2}{2}-1$ conditions that a curve of degree $n$ can be made
to satisfy freely exactly when $n<(2d-1)/3$. This generic situation is, however,
rare in our examples: on the benchmarks of \cite{Nosjde2021} and on the random
fields of Section \ref{randsec}, $\iota_C$ exceeds $n$ in all but a few cases,
because the curves meet $L_\infty$ non-transversally or at degenerate singular
points of ${\cal F}$
(Table \ref{tabdich}); the identity, not the generic bound, is what describes
them.

\begin{prop}
\label{propB}
Let $R_0=\exp(A/B)\prod_jp_j^{\,n_j}$ be an integrating factor
with $\gcd(A,B)=1$ and all $n_j\ne0$, and let $p$ be an affine singular point of $D_0$
with $\det DD_0(p)\ne0$ and $B(p)\ne0$.
\begin{enumerate}
\item If $p$ lies on none of the curves $p_j=0$, then $p$ is weak.
\item If $p$ lies on exactly one of them, $p_i=0$, smooth at $p$, then $p$ is
strong: $T(p)=-n_i\,\kappa$, where $\kappa\ne0$ is the eigenvalue of $DD_0(p)$
transverse to the curve.
\item If $p$ lies on exactly two of them, $p_i=0$ and $p_j=0$, smooth and
transverse at $p$, then $p$ is weak if and only if $n_i=n_j$, unless
$n_i=n_j=-1$, in which case nothing can be said.
\item If $p$ lies on exactly one of them, $p_i=0$, which has an ordinary node at
$p$, then $(1+n_i)\,T(p)=0$: $p$ is weak whenever $n_i\ne-1$.
\end{enumerate}
\end{prop}

\noindent
{\bf Proof:} At a singular point, $D_0(f)=q\,f$ gives $q(p)f(p)=0$, so
$q_j(p)=0$ whenever $p_j(p)\ne0$; and the cofactor
$L=D_0(A/B)=(B\,D_0(A)-A\,D_0(B))/B^2$ of the exponential factor vanishes at $p$
because $B(p)\ne0$. Differentiating $D_0(p_i)=q_ip_i$ at $p$ gives
$DD_0(p)^{\top}\nabla p_i(p)=q_i(p)\nabla p_i(p)$, so $q_i(p)$ is the eigenvalue
with left eigenvector $\nabla p_i(p)\ne0$, which is the one transverse to the
curve; it is non-zero because $\det DD_0(p)\ne0$. The integrating factor
condition $\sum_jn_jq_j+L+T=0$ at $p$ gives $T(p)=0$ in case 1 and
$T(p)=-n_iq_i(p)$ in case 2. In case 3 the left eigenvectors $\nabla p_i(p)$ and
$\nabla p_j(p)$ are independent, so $q_i(p)=\kappa_i$ and $q_j(p)=\kappa_j$ are the two
eigenvalues and $T(p)=\kappa_i+\kappa_j$; the integrating factor condition reads
$(1+n_i)\kappa_i+(1+n_j)\kappa_j=0$. If $T(p)=0$ then $\kappa_j=-\kappa_i\ne0$ and
$(n_i-n_j)\kappa_i=0$, so $n_i=n_j$; conversely, if $n_i=n_j\ne-1$ then
$\kappa_i+\kappa_j=0$. In case 4 write $p_i=\ell_1\ell_2+O(3)$ at $p$, with
$\ell_1,\ell_2$ independent linear forms; the two branches are invariant, so
their tangent lines are invariant by the linear part of $D_0$ at $p$, and
$\ell_1,\ell_2$ are left eigenvectors, with eigenvalues $\kappa_1,\kappa_2$.
Comparing the terms of order two in $D_0(p_i)=q_ip_i$ gives
$q_i(p)=\kappa_1+\kappa_2=T(p)$, and the integrating factor condition becomes
$(1+n_i)T(p)=0$. $\,\,\,\Box$

\medskip

The four cases exhaust the non-degenerate singular points off the curves of $B$
that can be weak. At such a point the eigenvalues are $\pm\kappa\ne0$, a
resonant saddle, which has exactly two local invariant analytic curves through
$p$, smooth and transverse \cite{Bru}; the branches at $p$ of the curves
$p_j=0$ are among them, so either no curve passes through $p$, or one passes
smoothly, or two pass smoothly and transversally, or one has an ordinary node
there. In case 2 the point is strong; so the weak points of the curves of an
integrating factor are at mutual intersections with equal exponents, at nodes
of a single curve, at degenerate singular points and on the curves of $B$.

\begin{cor}
\label{corsupp}
Let $R_0=\exp(A/B)\prod_jp_j^{\,n_j}$ be an integrating factor with
$\gcd(A,B)=1$. Then the affine part of $Z'$ is supported on the curve
$B\prod_jp_j=0$. Consequently
$$
c\;\le\;d^2-\sum_{p}\mu_p ,\qquad \mu_p=\dim{\cal O}_p/(N_0,M_0),
$$
the sum running over the affine singular points of $D_0$ off that curve.
\end{cor}

\noindent
{\bf Proof:} Let $p$ be an affine singular point with $B(p)\prod_jp_j(p)\ne0$.
In ${\cal O}_p$ each $p_j$ is a unit, so $q_j=D_0(p_j)/p_j=(N_0p_{j,x}+M_0p_{j,y})/p_j$
lies in the ideal $(N_0,M_0){\cal O}_p$; so does the cofactor
$L=D_0(A/B)=N_0(A/B)_x+M_0(A/B)_y$ of the exponential factor, since $B$ is a unit.
The integrating factor condition $T=-\sum_jn_jq_j-L$ then puts $T$ in
$(N_0,M_0){\cal O}_p$, so that $(N_0,M_0){\cal O}_p:T={\cal O}_p$ and $Z'$ has no
component at $p$. The bound follows because $Z'\subset Z$ and $Z$ has length $d^2$.
$\,\,\,\Box$

\medskip

Corollary \ref{corsupp} is the local form of Proposition \ref{prodprop} and of
case 1 of Proposition \ref{propB}: the whole local scheme of $Z$ at a singular
point off the curves, not only the point, lies on $\{T=0\}$. It also gives a
test: if, once some invariant curves have been found, $Z'_{\rm aff}$ still has
a component off them, then every Darboux integrating factor has a further curve
(of $\prod_jp_j$ or of $B$) through that component.

The next two results turn absorption into an exact prediction for a natural
class of fields. The first is an application of B\'ezout's theorem.

\begin{lema}
\label{fixedlemma}
Let $C=\{f=0\}$ be an irreducible curve of degree $n$ and $\ell_f={\rm
len}(Z'\cap C)$. If $\ell_f>mn$, then $f$ divides every element of $V_m$, and
$\hat f$ is a fixed component of the degree-$m$ part of $J$.
\end{lema}

\noindent
{\bf Proof:} Let $U\in V_m$, $U\ne0$. By Theorem \ref{thmres}, $U^{(m)}\in J_m$
vanishes on $Z'$, so if $\hat f$ does not divide $U^{(m)}$ the intersection of
$U^{(m)}=0$ with $C$ has length at least $\ell_f>mn$, against B\'ezout's theorem.
$\,\,\,\Box$

\medskip

The class is that of {\em logarithmic} fields: $f_1,\dots,f_r$ irreducible, of
degrees $d_1,\dots,d_r$, $P=\prod_if_i$, and $D_0$ dual to
\begin{equation}
\label{logform}
\omega_0=M_0\,dx-N_0\,dy=P\sum_{i=1}^r\lambda_i\,\frac{df_i}{f_i},
\end{equation}
with residues $\lambda_i\ne0$. These are the fields with the multivalued first
integral $H=\prod_if_i^{\lambda_i}$; family (G) of Section \ref{randsec} is of
this form, with $(f_1,f_2,h)$ and residues $(a+1,b+1,1)$.

\begin{teor}
\label{recthm}
Let $D_0$ be dual to (\ref{logform}) with $r\ge2$, residues non-zero and
pairwise distinct, $\gcd(M_0,N_0)=1$ and $T\not\equiv0$. Assume that the curves
meet pairwise transversally, at affine points only, with no three through a
point, and that one of them has a degree larger than all the others, say
$d_r>d_i$ for $i<r$. Put $m_*=\sum_id_i-d_r$. Then
$$
V_m=\{0\}\quad(1\le m<m_*),\qquad V_{m_*}=\C\,f_1\cdots f_{r-1}.
$$
\end{teor}

\noindent
{\bf Proof:} Put $H=\prod_if_i^{\lambda_i}$, so that $\omega_0=P\,d\log H$. Then
$R=H^{1/\lambda_r}/P=\prod_{i<r}f_i^{\,\lambda_i/\lambda_r-1}$ satisfies
$R\,\omega_0=\lambda_r\,d(H^{1/\lambda_r})$, so it is an integrating factor; its
exponents are non-zero because the residues are distinct, and Proposition
\ref{prodprop} gives $f_1\cdots f_{r-1}\in V_{m_*}$.

Let $p$ be a point where $f_i=0$ and $f_j=0$ cross, $i\ne j$. It lies on no other
curve, and in local coordinates $u=f_i$, $v=f_j$ one has
$\omega_0=e\,(\lambda_iv\,du+\lambda_ju\,dv)+O(2)$ with $e(p)\ne0$. Hence $p$ is a
non-degenerate singular point, so ${\rm len}_p(Z)=1$, and
$d\omega_0(p)=e(p)(\lambda_j-\lambda_i)\,du\wedge dv\ne0$, so $T(p)\ne0$: $p$ is a
strong point and ${\rm len}_p(Z')=1$ (Remark \ref{whatisZp}). On the curve
$f_i=0$ there are $d_i\sum_{j\ne i}d_j$ such points. For $i<r$ and $m\le m_*$,
$$
m\;\le\;\sum_jd_j-d_r\;<\;\sum_jd_j-d_i\;=\;\sum_{j\ne i}d_j ,
$$
so $\ell_{f_i}\ge d_i\sum_{j\ne i}d_j>md_i$, and by Lemma \ref{fixedlemma}
$f_i$ divides every element of $V_m$. The product $f_1\cdots f_{r-1}$, of
degree $m_*$, therefore divides every element of $V_m$ for $m\le m_*$, which
leaves only $0$ for $m<m_*$ and its scalar multiples for $m=m_*$. $\,\,\,\Box$

\medskip

For two curves of degrees $n<s$ the theorem reads $V_1=\dots=V_{n-1}=0$ and
$V_n=\C f$, $f$ the curve of degree $n$: a curve of any degree comes out of a
one-dimensional kernel, without knowing the other curve, the residues or $n$,
and then $R=f^{\alpha}$ follows from the scalar equation $\alpha q=-T$, $q$ the
cofactor of $f$.

\begin{obs}
\label{tierem}
The hypothesis of a unique curve of maximal degree is where uniqueness is decided.
If two curves share the maximal degree, each of the two products obtained by
omitting one of them lies in $V_{m_*}$, so $\dim V_{m_*}\ge2$ and a single kernel
no longer isolates the curves: the extraction step is needed. In family (G) the
degrees of $(f_1,f_2,h)$ are $(1,2,1)$ for G2, G4, G6 and $(2,2,1)$ for G1, G3,
G5. In the first three the theorem predicts $V_1=0$ and $V_2=\C f_1h$, which we
checked, and these are the three fields where step 4 recovered all the curves in
seconds; the other three, with a tie, are those where step 4 timed out
(Table \ref{tabrand}). Table \ref{tabrec} checks the theorem on random logarithmic
fields with curves of degrees up to four. The theorem and its proof were
suggested by an independent reading of a previous version of this paper (see the
Declarations).
\end{obs}

\begin{table}[h]
{\begin{center} {\scriptsize
\begin{tabular}{|c|c|c|c|}
\hline
degrees $d_i$ & $m_*$ & $\dim V_m$, $m=1,2,\dots$ & $V_{m_*}$ \\
\hline
$1,2,3$ & 3 & $0,0,1,4$ & $\C f_1f_2$ \\
$2,3$ & 2 & $0,1,4$ & $\C f_1$ \\
$2,4$ (two fields) & 2 & $0,1,3$ & $\C f_1$ \\
$3,4$ & 3 & $0,0,1,4$ & $\C f_1$ \\
$2,2,3$ & 4 & $0,0,0,1,5$ & $\C f_1f_2$ \\
$1,2,1$ (G2, G4, G6) & 2 & $0,1$ & $\C f_1h$ \\
\hline
$2,2$ (tie) & -- & $0,2,6$ & -- \\
\hline
\end{tabular} }
\end{center}}
\caption{\footnotesize Theorem \ref{recthm} on random logarithmic fields
(\ref{logform}) with rational residues and curves with integer coefficients, and
on the fields of family (G) with a unique curve of maximal degree; the last row
is a field with two curves of the same degree, outside the theorem.}
\label{tabrec}
\end{table}

\begin{obs}
\label{dicho}
Without an integrating factor nothing constrains the weak points, and on
family (P) they are numerous: the mutual intersections of the two planted curves
and, in (P)4, the node of the singular curve $f_1$ (which splits into two lines
over $\mathbb{Q}(\sqrt{17})$). On the smooth curves of (P) $\lambda_C$ equals
${\rm len}(Z_{\rm aff}\cap C)$, so that the {\em affine} absorption vanishes,
while on families (I) and (G) $\lambda_C=0$ (Table \ref{tabdich}). This is not,
however, what separates the families. The projective $\ell_f$ is of the same
order on all three ($2$--$6$ on (P), $3$--$8$ on (I) and (G)), and adding
$\lambda_C$ back would change the bound of Proposition \ref{absprop} by at most
one degree. What differs is the global length $c$ of $Z'$: $c-\ell_f$ is $13$--$22$
on (P) and $1$--$4$ on (I) and (G). Accordingly, the degree from which
Proposition \ref{absprop} guarantees a multiple of the curve in $V_m$ is $n+1$
or $n+2$ on (I) and (G), and between $n+4$ and $n+6$, always above $d$, on (P),
where indeed nothing appears below the trivial part.
Theorem \ref{thmA} describes $\ell_f$; Corollary \ref{corsupp} explains the
affine part of $c$ (Table \ref{tabsupp}). On (I) and (G) the singular points off
the two curves, of total length $2$--$10$, lie entirely on $\{T=0\}$ and leave
nothing in $Z'$; on (P) they remain in $Z'$ in full, with total length $10$--$14$,
which is most of $c-\ell_f$. The part of $c$ at infinity is not covered by the
corollary, and on (I) it is not small.
\end{obs}

\begin{obs}
\label{noninvrem}
Invariance is sufficient for absorption, not necessary for membership in $V_m$:
in example 5 of \cite{Nosjde2021}, $V_9$ is spanned by an irreducible polynomial
of degree $9$ which is not invariant, and in example 3 the non-invariant line
$y=0$ has a two-dimensional space of multiples in $V_{12}$. The procedure of
Section \ref{procsec} therefore certifies every candidate.
\end{obs}

\begin{obs}
\label{abscount}
Theorem \ref{thmA} is stated for smooth curves because Lemma \ref{loclemma} is.
The index formula of \cite{Bru} holds for any invariant curve, with $\chi(C)$ the
arithmetic Euler characteristic $3n-n^2$, but at a singular point of $C$ the
length ${\rm len}_p(Z\cap C)$ and $\zeta_p(C)$ may differ: on the five singular
curves of Table \ref{tabdich} the length of the singular scheme of ${\cal F}$
along $C$ exceeds $n(d+2-n)$ by one, while on the seventeen smooth ones it equals
$n(d+2-n)$, as the theorem requires. Index formulas of this kind also underlie
the bound $n\le d+2$ for invariant curves with only nodal singularities
\cite[Theorem 1]{CeLN}.
\end{obs}

\section{The cofactor of ${\cal I}$ with respect to $D_0$}
\label{cofD0}

The prescription with respect to $D_0$ is different, and this is the point we
wish to stress.

\begin{prop}
\label{IisDPofD0}
${\cal I}$ is a Darboux polynomial of $D_0$, with cofactor
$Q_0=\sum_i \mu_i q_i$, where $\mu_i$ is the multiplicity of $p_i$ in
${\cal I}$ and $q_i$ its cofactor. In the regular case ${\cal I}=\prod_ip_i$
and $Q_0=\sum_i q_i$.
\end{prop}

\noindent
{\bf Proof:} Immediate from Lemma \ref{Idenom} and the multiplicativity of
cofactors recalled in Section \ref{prelim}. $\,\,\,\Box$

\begin{teor}
\label{QnotdivD0}
Write $L \equiv D_0(A/B)$ for the cofactor of the exponential factor of $R_0$,
a polynomial of degree at most $d-1$ which vanishes exactly when $A/B$ is
constant, so that (\ref{pscond}) reads $\sum_i n_iq_i+L+\dv(D_0)=0$. Then
\begin{equation}
\label{Q0diff}
Q_0-\dv(D_0) \;=\; \sum_i (\mu_i+n_i)\,q_i \;+\; L ,
\end{equation}
and consequently $Q_0=\dv(D_0)$ if and only if $R_0\,{\cal I}$ is a Darboux
first integral of $D_0$ -- possibly a constant. It is a constant precisely when
$R_0=\kappa/{\cal I}$, that is, when ${\cal I}$ is itself a polynomial inverse
integrating factor of $D_0$.
\end{teor}

\noindent
{\bf Proof:} (\ref{Q0diff}) is Proposition \ref{IisDPofD0} together with
(\ref{pscond}). Its right-hand side is the logarithmic derivative along $D_0$ of
$\exp(A/B)\prod_ip_i^{\,n_i+\mu_i}=R_0\,{\cal I}$, which therefore vanishes if
and only if that function is a first integral; it is of Darboux form by
construction. It is constant if and only if $n_i=-\mu_i$ for every $i$ and $A/B$
is constant, which is $R_0=\kappa/{\cal I}$. $\,\,\,\Box$

\begin{lema}
\label{iifelem}
If a rational function $V$ is an inverse integrating factor of $D_0$, then
$D_0$ has a non-constant Darboux first integral.
\end{lema}

\noindent
{\bf Proof:} That $1/V$ is an integrating factor says that the rational $1$-form
$\omega \equiv (M_0\,dx-N_0\,dy)/V$ is closed. A closed rational $1$-form on
$\C^2$ decomposes as $\omega=dR+\sum_i\lambda_i\,df_i/f_i$, with $R$ rational
and the $f_i$ the irreducible factors of the polar divisor: the polar parts of
order at least two are exact, and the simple poles contribute the logarithmic
terms. A first integral is therefore $I_0=R+\sum_i\lambda_i\log f_i$, and
$\exp(I_0)=e^{R}\prod_if_i^{\lambda_i}$ is one of Darboux form, non-constant
because $I_0$ is. $\,\,\,\Box$

\begin{cor}
\label{lpsreach}
Suppose (\ref{sd2}) admits no non-constant Darboux first integral -- by Remark
\ref{darbvselem} this is the case whenever its Liouvillian first integral is
not elementary. Then
$$
Q_0 \;\ne\; \dv(D_0) ,
$$
and the $LPS$ prescription applied to $D_0$ provably cannot produce ${\cal I}$.
\end{cor}

\noindent
{\bf Proof:} By Theorem \ref{QnotdivD0}, $Q_0=\dv(D_0)$ makes $R_0{\cal I}$ a
Darboux first integral, which under the hypothesis must be constant, that is
$R_0=\kappa/{\cal I}$. But then ${\cal I}$ is an inverse integrating factor of $D_0$
and Lemma \ref{iifelem} produces a non-constant Darboux first integral,
against the hypothesis. $\,\,\,\Box$

\begin{obs}
\label{whytry}
Lemma \ref{iifelem} closes the case that the constant alternative of Theorem
\ref{QnotdivD0} leaves open, and it is worth isolating because it also delimits
the {\em planar} branch of $LPS$. That branch searches for polynomial inverse
integrating factors of a planar field; by the lemma, a planar system possessing
one has an elementary first integral. Planar $LPS$ in its polynomial and
rational forms is therefore confined, by its own shape, to the elementary case.
The algebraic variant of $LPS$ \cite{LPS}, which searches for $V$ with $V^k$
polynomial \cite[Remark~5.8]{SCoPe}, is not covered by the lemma,
whose proof uses the rationality of $V$ in an essential way: for an algebraic
$V$ the closed $1$-form $\omega$ has algebraic coefficients, and its integral is
in general an abelian integral, about which the lemma says nothing.

The restriction to the planar case is essential here, and it is what the second
branch of \cite{LPS} is for. Lemma \ref{iifelem} rests on the structure of
closed rational $1$-forms in two variables, and that structure has no
counterpart for the object searched in the $3$-dimensional branch, which is an
inverse Jacobi last multiplier of a Cartan field rather than an inverse
integrating factor of a $1$-form. Indeed the relevant structural theorem there,
due to Zhang \cite{Zha}, attaches a Darbouxian Jacobi multiplier to
{\em Liouvillian} integrability, not to elementary integrability, so no
conclusion of the present kind can be drawn in that setting. The delimitation
above therefore says where the planar linear search cannot help, and at the same
time says why the Jacobi branch of \cite{LPS} changes the object of the search.
\end{obs}

\begin{obs}
\label{notconverse}
The existence of a non-constant Darboux first integral does {\em not} force
$Q_0=\dv(D_0)$: what (\ref{Q0diff}) characterises is whether the particular
function $R_0\,{\cal I}$ is one. Example \ref{exC} below, and examples 0, 5, 7, 9 and 10 of \cite{Nosjde2021} (Remark \ref{whySCoPe}), exhibit
systems with a Darboux first integral and $Q_0 \ne \dv(D_0)$.
\end{obs}

\begin{exem}
\label{exA}
{\rm (elementary; $Q_0=\dv(D_0)$.)} For
$D_0=x(x-1)\partial_x+y(3x+2y-2)\partial_y$ one has the invariant lines $x$, $y$
and $x+y-1$, with cofactors $x-1$, $3x+2y-2$ and $x+2y$, and
$\dv(D_0)=5x+4y-3$. The integrating factor
$R_0=x^{-5}y\,(x+y-1)^{-3}$ gives
$D_1=-x(x-2y-1)\partial_x-y(8x+5y-5)\partial_y$ and
${\cal I}=xy(x+y-1)$, whence $Q_0=(x-1)+(3x+2y-2)+(x+2y)=5x+4y-3=\dv(D_0)$.
Accordingly $R_0{\cal I}=x^{-4}y^2(x+y-1)^{-2}$ is a first integral, as one
checks from $-4(x-1)+2(3x+2y-2)-2(x+2y)=0$.
\end{exem}

\begin{exem}
\label{exB}
{\rm (Liouvillian, not elementary; the case $g\ne$ const.)} Let
$$
D_0 = x\,\partial_x + \big((1+2x^2)y+x^2\big)\,\partial_y , \qquad
R_0 = e^{-x^2}x^{-2},
$$
so that $\dv(D_0)=2(x^2+1)$ and one verifies $D_0(R_0)+\dv(D_0)R_0=0$. The
first integral is
$$
I_0 \;=\; -\,\frac{y\,e^{-x^2}}{x} \;+\; \int e^{-x^2}dx ,
$$
Liouvillian and not elementary. Here $d\log R_0=-2(x^2+1)\,dx/x$, so
$\alpha=-2(x^2+1)$, $\beta=0$, $\gamma=x$, and $g=\gcd(\alpha,\beta)$ is
$x^2+1$ up to a constant. By Lemma \ref{Idenom}, $D_1=\partial_y$ and
${\cal I}=x/(x^2+1)$, up to constant factors: this field falls under Remark
\ref{Inotpoly}, like example 11. If the primitivity of $(N_1,M_1)$ is dropped
and one takes $(N_1,M_1)=(0,-2(x^2+1))$, then ${\cal I}=x$ is a polynomial and
the two prescriptions read
$$
D_1({\cal I})=0=\dv(D_1)\,{\cal I}, \qquad\qquad
D_0({\cal I})=1\cdot{\cal I}, \quad Q_0=1 \ne 2(x^2+1)=\dv(D_0),
$$
in agreement with (\ref{Q0diff}), whose right-hand side is
$(1-2)\cdot1+D_0(-x^2)=-1-2x^2$. Note that $Q_0=1$ is a perfectly admissible
cofactor in the sense of \cite[Theorems~2.1 and~4.1]{SCoPe}; it is
simply not the divergence.
\end{exem}

\begin{exem}
\label{exBern}
{\rm (Liouvillian, not elementary, with a polynomial ${\cal I}$.)} The
substitution $u=1/y$ turns the linear equation of Example \ref{exB} into the
Bernoulli equation of the field
$$
D_0 = x\,\partial_x - y\,\big(1+2x^2+x^2y\big)\,\partial_y ,\qquad
\dv(D_0)=-2x^2(1+y),
$$
with first integral and integrating factor
$$
I_0 = -\,\frac{e^{-x^2}}{x\,y}+\int e^{-x^2}dx ,\qquad
R_0=\frac{e^{-x^2}}{x^2y^2}.
$$
Now $d\log R_0=-2\big((x^2+1)y\,dx+x\,dy\big)/(xy)$ has a primitive numerator,
$g$ is constant, and Lemma \ref{Idenom} gives
$$
D_1 = x\,\partial_x - (x^2+1)\,y\,\partial_y ,\qquad {\cal I}=xy ,
$$
which satisfies $D_1({\cal I})=\dv(D_1)\,{\cal I}$. The cofactors of $x$ and $y$
are $1$ and $-(1+2x^2+x^2y)$, so $Q_0=-x^2(y+2)\ne\dv(D_0)$.

This system has no Darboux first integral, so it satisfies the hypothesis of
Corollary \ref{lpsreach}. By Remark \ref{darbvselem} it suffices to exclude an
elementary first integral, and by \cite{PrSi} such an integral would give an
integrating factor $R$ algebraic over $\C(x,y)$. Then $R/R_0=\Phi(I_0)$ for some
function $\Phi$ of one variable. Put $w=e^{-x^2}/(xy)$ and $E=\int e^{-x^2}dx$,
so that $I_0=E-w$ and $R_0=w^2e^{x^2}$. Fixing a generic $x$ and letting $y$
vary shows that $\Phi$ is an algebraic function. It is not constant, since
$R_0$ is not algebraic. Hence $E-w$, and with it $E$, is algebraic over
$\C(x,y,e^{x^2})$. Since $E$ does not depend on $y$, it is algebraic over
$\C(x,e^{x^2})$, which contradicts Liouville's theorem that $\int e^{-x^2}dx$
is not elementary.

Corollary \ref{lpsreach} therefore applies, and its conclusion
$Q_0\ne\dv(D_0)$ is confirmed by the direct computation above. By the
corollary, the $LPS$ prescription cannot produce ${\cal I}=xy$ here, although
$xy$ is a product of Darboux polynomials of degree $1$.
\end{exem}

\begin{exem}
\label{exC}
{\rm (the converse fails.)} For the same $D_0$ as in Example \ref{exA} take
instead $R_0=x^{-3}(x+y-1)^{-2}$, which omits the invariant line $y$. Then
${\cal I}=x(x+y-1)$ and $Q_0=(x-1)+(x+2y)=2x+2y-1 \ne \dv(D_0)$, although the
system does have the rational first integral $y\,x^{-2}(x+y-1)^{-1}$.
\end{exem}

\section{The benchmark fields}

We number the benchmark fields of \cite{Nosjde2021} as there, and call
{\em example 0} the field of its Section 2.3.
\label{benchsec}

\begin{obs}
\label{whySCoPe}
Corollary \ref{lpsreach} is what delimits the two methods against each other in
principle; the benchmarks of \cite{Nosjde2021} show where they stand in
practice. For each of them we computed ${\cal I}$ from $R_0$ by Lemma
\ref{Idenom}, its cofactor $Q_0$, and -- by integrating the closed $1$-form
$R_0(M_0\,dx-N_0\,dy)$ where possible -- the status of the first integral.

\begin{center}
\begin{tabular}{|l|c|c|c|l|}
\hline
Ex. & $R_0$ & $\deg{\cal I}$ & $Q_0=\dv(D_0)$ & Darboux first integral \\
\hline
0 & rational & 7  & no & yes (elementary) \\
\hline
1  & exponential factor & 6  & no & none found \\
\hline
3  & exponential factor & 14 & no & none found \\
\hline
5  & rational & 10 & no & yes (elementary) \\
\hline
7  & rational & 7  & no & yes (elementary) \\
\hline
8  & rational & 7  & {\bf yes} & yes (rational) \\
\hline
9  & rational & 6  & no & yes (rational) \\
\hline
10 & algebraic & 8  & no & yes (rational) \\
\hline
11 & exponential factor & --- & --- & none found \\
\hline
\end{tabular}
\end{center}

\noindent
(For example 11 the entries are empty because ${\cal I}$ is not a polynomial
there; see Remark \ref{Inotpoly}.) Whenever $R_0$ is rational, Lemma
\ref{iifelem} already guarantees an elementary first integral, and the
integration of $R_0(M_0\,dx-N_0\,dy)$ makes it explicit:
$$
\begin{array}{ll}
\mbox{0:} & \dfrac{y^3}{x-y^3}-\log(xy^2-1), \\[3mm]
\mbox{5:} & \dfrac{y^6}{3\,(y^6-3x)}+\log(4xy-y^4+3), \\[3mm]
\mbox{7:} & \dfrac1x+\dfrac{i\sqrt3}{6}\,
\log\dfrac{x^2y-x-i\sqrt3}{x^2y-x+i\sqrt3}, \\[3mm]
\mbox{9:} & \dfrac{x^{10}-x^2y^9-y^{10}}{(2x^6+x^2y-2y^4)^3}, \\[3mm]
\mbox{8:} & \dfrac{x^4+y^2-1}{(x-y)(x^2+y-1)}, \\[3mm]
\mbox{10:} & \dfrac{x^3\,\big(4x^2+8xy^2-36xy+27x+4y^4-4y^3\big)}
{\big(x^2+2xy^2-6xy+y^4\big)^{3}} ,
\end{array}
$$
each verified symbolically. Two mechanisms hide these integrals from a test
that only looks for linear relations among the cofactors of the invariant
curves occurring in $R_0$: an exponential factor that does not occur in $R_0$
(for 0 and example 5 it is $\exp(y^3/(x-y^3))$, respectively
$\exp(y^6/(y^6-3x))$, built on the curve that occurs squared in $R_0$), and
invariant curves that are irreducible over $\Q$ but not over $\C$ (in example 7
the sextic $x^4y^2-2x^3y+x^2+3=(x^2y-x)^2+3$ splits into two conjugate
invariant curves carrying different exponents); in example 10, similarly, the
first integral uses the invariant line $x$, which is absent from $R_0$.
For the three fields whose $R_0$ carries an essential exponential factor no
Darboux first integral was found, but we have not proved that none exists.

The consequence for the comparison is this. In every field where ${\cal I}$ is
a polynomial, except example 8, one has $Q_0\ne\dv(D_0)$ by direct computation,
so on those fields the $LPS$ branch of $SCoPe$ misses ${\cal I}$ and the finite
enumeration of \cite[Sections~2--4]{SCoPe} is needed. For
0, 5, 7, 9 and 10 this is an instance of Remark \ref{notconverse}, not
of Corollary \ref{lpsreach}, whose hypothesis fails there; for examples 1 and 3
it is consistent with the corollary, which would apply if their first integrals
are, as we expect, not elementary. A small field for which the hypothesis is
certified, and ${\cal I}$ is a polynomial, is given in Example \ref{exBern}.
Example 8 is the only benchmark with
$Q_0=\dv(D_0)$, and it is also the one whose pencil of Darboux polynomials is
analysed in \cite[Section~6.3]{SCoPe}. Theorem \ref{QnotdivD0} accounts for the
coincidence: $Q_0=\dv(D_0)$ makes $R_0{\cal I}$ a Darboux first integral, and a
pencil is what a rational first integral produces.
\end{obs}

\begin{obs}
\label{expcases}
Three of the nine benchmarks -- examples 1, 3 and 11 -- do not satisfy
(\ref{pscond}) with $L=0$ and the invariant curves listed for them: an
exponential factor is present. Carrying out the computation, one finds for
example 1
$$
R_0 = \frac{\exp\!\big(1/(4xy-3)\big)}{(4xy-3)^{2}\,(x-y^2)^{2}},
\qquad {\cal I} = (x-y^2)\,(4xy-3)^{2},
$$
and for example 3, with the same shape,
$$
R_0 = \frac{\exp\!\big(1/(2xy^4-3)\big)}{(2xy^4-3)^{2}\,(x-y^4)^{2}},
\qquad {\cal I} = (x-y^4)\,(2xy^4-3)^{2}.
$$
In both, $B$ is one of the invariant curves and occurs squared in ${\cal I}$,
as Lemma \ref{Idenom} predicts, and in both $Q_0 \ne \dv(D_0)$ by direct
computation, as Corollary \ref{lpsreach} predicts if, as we expect, these two
fields have no Darboux first integral. Two consequences are worth stating. First, for
these fields ${\cal I}$ is {\em not} the square-free product $\prod_ip_i$
of the regular case: in example 3 the true
${\cal I}$ has degree $14$ against the $9$ of $\prod_ip_i$, so a search
conducted at the lower degree cannot find it. Second, example 3, the only
benchmark that $SCoPe$ does not close with its default thresholds
\cite{SCoPe}, belongs to this group.

Example 11 is different again, and it explains an exclusion. There
$R_0=\exp\big(-(x^2-y^2)^2\big)$, so that $d\log R_0$ is already a polynomial
$1$-form, $\gamma=1$, and $g=\gcd(\alpha,\beta)=4(x^2-y^2)$. By Lemma
\ref{Idenom},
$$
D_1 = y\,\partial_x+x\,\partial_y , \qquad
{\cal I} = \frac{1}{4(x-y)(x+y)} ,
$$
which is not a polynomial. This is precisely the inverse integrating factor
$1/((x-y)(x+y))$ on account of which \cite{Nosjde2021} places example 11 outside
the scope of its algorithms; Lemma \ref{Idenom} identifies the mechanism, namely
that the numerator $1$-form of $d\log R_0$ is not primitive. Note also that
$x+y$ is not an invariant curve of $D_0$ -- only $x-y$ is -- so the obstruction
is not a missing Darboux polynomial.
\end{obs}

\section{Uniqueness of ${\cal I}$ and a stopping criterion}
\label{uniq}

\begin{prop}
\label{uniqprop}
If (\ref{sd2}) admits no Darboux first integral, then $R_0$ is unique up to a
multiplicative constant, and consequently $D_1$ and ${\cal I}$ are unique up to
a multiplicative constant.
\end{prop}

\noindent
{\bf Proof:} Two Darboux integrating factors differ by a first integral which is
itself of Darboux form, so under the hypothesis there is only one up to
constants. Then $d\log R_0$ is unique, and Lemma \ref{Idenom} determines
$(N_1,M_1,{\cal I})$ from it up to a common constant. $\,\,\,\Box$

\begin{obs}
\label{stopping}
This is the practical counterpart of Theorem \ref{QnotdivD0}, and it is what
makes the elimination usable in the non-elementary case. Two families of
solutions of the {\em complete} system -- the linear relation
$M_0N_1-M_1N_0={\cal I}\dv(D_0)$ together with $D_1({\cal I})=\dv(D_1){\cal I}$ --
are always present and carry no information: the branch ${\cal I}=0$,
$D_1=hD_0$, whenever the degrees allow a non-zero polynomial $h$, and the
multiples $(hD_1,h{\cal I})$ of a solution, since
$(hD_1)(h{\cal I})-\dv(hD_1)\,h{\cal I}=h^2\big(D_1({\cal I})-\dv(D_1){\cal I}\big)$.
Under the hypothesis of the proposition, the solutions with ${\cal I}\ne0$ whose
$(N_1,M_1,{\cal I})$ has no common factor form a single line through the origin,
and normalising one coefficient leaves a point. Hence, among such primitive
solutions:
\begin{itemize}
\item every parameter surviving beyond that one scaling is spurious, and its
presence signals either an over-large degree for the ansatz or a missing
condition -- it should not be accepted as a pencil;
\item conversely, two primitive solutions with ${\cal I}\ne0$ that are not
proportional give two Darboux integrating factors with different
$d\log R_0$, and hence a {\em proof} that the system has a Darboux first
integral (the linear relation alone always has large families of
solutions; see Example \ref{exfrob});
\item once ${\cal I}$ is factored into the $p_i$, the linear system
$\sum_in_iq_i+D_0(A/B)=-\dv(D_0)$ for the exponents has trivial nullspace, so
$R_0$ is recovered without further choices. In the elementary case that
nullspace is exactly the family of Darboux first integrals.
\end{itemize}
\end{obs}

\section{The procedure}
\label{procsec}

The results above suggest computing $V_m$ for $m=1,2,\dots$ and reading the
invariant curves off it. Each $V_m$ is the projection of the kernel of a sparse
linear system in $m(m+1)+\binom{m+2}{2}$ unknowns, with coefficients in the
field of definition of $D_0$; equivalently, a single Gr\"obner basis of $J$
gives all the $V_m$ at once. We use the linear systems because they are
easy to implement in any system and their cost is negligible against that of the
extraction step on our examples.

\begin{algor}
\label{procalg}
{\rm Input: $D_0$ and a degree bound $m_{\max}$.} For $m=1,\dots,m_{\max}$:
\begin{enumerate}
\item compute a basis $U_1,\dots,U_s$ of $V_m$; if $s=0$, continue. (One may
pass to a complement of the trivial part $\{uM_0+vN_0\}$, Remark \ref{trivrem},
to reduce $s$; but whether a subspace contains a multiple of a given $f$ depends
on the complement chosen, while Proposition \ref{absprop} guarantees a multiple in
$V_m$ itself. All our computations use the full $V_m$.);
\item {\bf (factors)} factor each $U_j$ over $\Q$;
\item {\bf (extactic)} if $2\le s\le s_0$, factor the extactic polynomial
$$E=\det\big(D_0^{\,i}(U_j)\big)_{0\le i<s,\ 1\le j\le s}.$$ By Pereira's theorem
\cite{Per,CLP}, $E\equiv0$ if and only if $U_1,\dots,U_s$ are linearly dependent
over the field of rational first integrals of $D_0$, and otherwise every
invariant curve $f=0$ such that $f$ divides some non-zero element of
$\langle U_1,\dots,U_s\rangle$ divides $E$;
\item {\bf (extraction)} if $s\le s_1$, solve the bilinear system $D_0(p)=q\,p$
with $p\in V_m$ and $q$ supported in the Newton set $S$ of the cofactors
\cite{ChezeSparse,SCoPe}, by a Gr\"obner basis and a decomposition into prime
components; take the rational points of the zero-dimensional components, and
read a pencil of Darboux polynomials with a common cofactor off a
positive-dimensional component;
\item {\bf (certification)} keep each irreducible factor $f$ found in steps
2--4 with $f\mid D_0(f)$, exactly.
\end{enumerate}
Stop as soon as the certified curves admit an integrating factor of the form of
Section \ref{prelim}, which is a linear problem in the exponents (Remark
\ref{stopping}), or at $m_{\max}$.
\end{algor}

Steps 1, 2 and 5 are linear algebra and factorisation. Step 3 is a determinant
of size $s$, and step 4 is a small bilinear problem in $s+|S|$ unknowns -- the
same problem as the closing device of \cite{SCoPe}, restricted to $V_m$. In our
implementation $s_0=3$, and $s_1$ is chosen by the cost of step 4.

The procedure has no a priori degree bound: by Proposition \ref{prodprop} the
curves of an integrating factor $\prod_if_i^{\alpha_i}$ lie in $V_m$ for
$m=\sum_i\deg f_i$, but bounding that degree in terms of $D_0$ is the Poincar\'e
problem, which has no general solution. Nor does a non-zero $V_m$ at the generic
threshold of Corollary \ref{threshold} mean that all the curves have been found:
for $D_0=x\partial_x+3y\partial_y$, where $c=1$ and $m_{\rm gen}(c)=1$, the
invariant curve $y-x^3$ can only appear in degree $3$. What the stopping rule
guarantees is weaker and more useful: on that field $xy\in V_2$, and $1/(xy)$ is
already an integrating factor. Unlike the algorithm of \cite{ChCo}, which is
complete for a given degree bound and has a proven complexity, the procedure is
a semi-algorithm, and its interest is in where the information appears
(Section \ref{abssec}) and in its cost in practice.

\section{Experiments}
\label{expsec}

Steps 1--3 and 5 were implemented twice, in SymPy (arithmetic modulo a large
prime for the dimensions, exact over $\Q$ for the bases) and in Maple 17; the
two agree degree by degree on all nine benchmarks -- dimensions of $E_m$ and
$V_m$, and curves found. Their timings below are Maple 17 on an AMD Ryzen 7 (5000
series) notebook, cumulative from $m=1$. Step 4 was implemented only with
{\sc Singular} \cite{Sing}, driven from SymPy on a different machine (a Linux
container), so its timings are indicative; its output is certified by step 5.
The lengths of Theorem \ref{thmres} and the absorbed lengths of Section
\ref{abssec} were computed independently with {\sc Singular}, as multiplicities
of the homogeneous ideals $(F,G)$, $(F,G):W$ and $J:\hat f$. All scripts and logs
are provided as ancillary files with the arXiv version of this paper.

\subsection{The benchmark fields}
\label{benchsec2}

Table \ref{tablen} checks Theorem \ref{thmres}: for every benchmark the defect
$\binom{m+2}{2}-\dim V_m$ stabilises at the length of $Z'$ computed
independently.

\begin{table}[h]
{\begin{center} {\footnotesize
\begin{tabular}{|l|c|c|c|c|c|c|c|c|c|}
\hline
Ex. & 0 & 1 & 3 & 5 & 7 & 8 & 9 & 10 & 11 \\
\hline
$d$ & 7 & 7 & 17 & 15 & 6 & 6 & 16 & 2 & 4 \\
length of $Z$ ($=d^2$) & 49 & 49 & 289 & 225 & 36 & 36 & 256 & 4 & 16 \\
length of $Z'$ & 21 & 22 & 97 & 69 & 12 & 12 & 66 & 3 & 6 \\
measured defect & 21 & 22 & 97 & 69 & 12 & 12 & 66 & 3 & 6 \\
affine part of $Z'$ & 13 & 6 & 16 & 20 & 0 & 8 & 62 & 3 & 0 \\
\hline
$m_{\rm gen}(c)$ & 6 & 6 & 13 & 11 & 4 & 4 & 11 & 2 & 3 \\
first $m$ with $V_m\ne0$ & 5 & 6 & 11 & 9 & 3 & 3 & 6 & 2 & 2 \\
\hline
\end{tabular} }
\end{center}}
\caption{\footnotesize Theorem \ref{thmres} and Corollary \ref{threshold} on the
benchmarks of \cite{Nosjde2021}. ``Measured defect'' is
$\binom{m+2}{2}-\dim V_m$ for large $m$; the lengths are computed in {\sc
Singular}.}
\label{tablen}
\end{table}

In seven of the nine fields the first non-zero $V_m$ comes before the generic
threshold, by up to five degrees (example 9); in examples 1 and 10 it comes
exactly at the threshold. Table \ref{tabbench} shows what
the procedure extracts, and Table \ref{tababs} compares the first appearance of
each curve with the bound of Proposition \ref{absprop}.

\begin{table}[h]
{\begin{center} {\scriptsize
\setlength{\tabcolsep}{2pt}
\begin{tabular}{|c|p{6.2cm}|p{5.6cm}|c|}
\hline
Ex. & steps 1--3 and 5 (Maple; degree $m$, cumulative time) & step 4 ({\sc Singular}) & curves of $R_0$ \\
\hline
0 & $y$, $xy^2-1$ ($m=5$); $x$ (6); $x-y^3$ (7): 0.4 s & -- & all \\
1 & $x-y^2$, $4xy-3$ ($m=6$): 0.3 s & -- & all \\
3 & $x-y^4$, $2xy^4-3$ ($m=11$): 8.0 s & -- & all \\
5 & $y$, $y^4-4xy-3$ ($m=10$): 3.7 s & $y^6-3x$ ($m=10$, 2.8 s) & all \\
7 & $x$ ($m=3$): 0.0 s & $x^4y^2-2x^3y+x^2+3$ ($m=6$, 110 s) & all \\
8 & $x-y$, $x^2+y-1$ ($m=3$): 0.0 s & pencil $\langle x^4+y^2-1,\,(x-y)(x^2+y-1)\rangle$ ($m=4$, 10 s) & all \\
9 & $2x^6+x^2y-2y^4$ ($m=6$): 0.4 s; $x^{10}-x^2y^9-y^{10}$ (11): 7.7 s & -- & all \\
10 & $x$ ($m=2$; a factor of $N_0$, trivial part): 0.0 s & both quartics ($m=5$, 2.1 s) & quartics \\
11 & $x-y$ ($m=2$): 0.0 s & -- & --$^*$ \\
\hline
\end{tabular} }
\end{center}}
\caption{\footnotesize The procedure on the benchmarks. $^*$Example 11 has the
integrating factor $\exp(-(x^2-y^2)^2)$, which involves no invariant curve; $x-y$
is invariant but does not occur in it. In example 9 the second curve is the
numerator of the rational first integral of Remark \ref{whySCoPe}; in example 10
the line $x$ does not occur in $R_0$ either.}
\label{tabbench}
\end{table}

\begin{table}[h]
{\begin{center} {\scriptsize
\setlength{\tabcolsep}{2pt}
\begin{tabular}{|c|l|c|c|c|c|}
\hline
Ex. & $f$ & $n$ & $\ell_f$ & bound & observed \\
\hline
0 & $x$; $y$; $x-y^3$; $xy^2-1$ & 1; 1; 3; 3 & 1; 4; 12; 14 & 6; 6; 6; 6 & 6; 5; 6; 5 \\
1 & $x-y^2$; $4xy-3$ & 2; 2 & 11; 11 & 6; 6 & 6; 6 \\
3 & $x-y^4$; $2xy^4-3$ & 4; 5 & 44; 53 & 13; 13 & 11; 11 \\
5 & $y$; $y^4-4xy-3$; $y^6-3x$ & 1; 4; 6 & 8; 33; 45 & 11; 12; 12 & 10; 10; 10 \\
7 & $x$; $x^4y^2-2x^3y+x^2+3$ & 1; 6 & 4; 12 & 4; 6 & 3; 6 \\
8 & $x-y$; $x^2+y-1$; $x^4+y^2-1$ & 1; 2; 4 & 4; 8; 12 & 4; 4; 4 & 3; 3; 4 \\
9 & $2x^6+x^2y-2y^4$; $x^{10}-x^2y^9-y^{10}$ & 6; 11 & 66; 66 & 6; 11 & 6; 11 \\
10 & $x$; two quartics & 1; 4; 4 & 2; 2; 3 & 2; 5; 4 & 2; 5; 4 \\
11 & $x-y$ & 1 & 3 & 3 & 2 \\
\hline
\end{tabular} }
\end{center}}
\caption{\footnotesize Absorbed lengths $\ell_f$ (Proposition \ref{absprop}) and
the first degree in which a multiple of $f$ lies in $V_m$: the bound
$n+m_{\rm gen}(c-\ell_f)$ of the proposition and the observed value. The bound is
attained in $11$ of the $22$ cases and beaten by one or two degrees in the
others, since products of curves absorb jointly.}
\label{tababs}
\end{table}

\subsection{Random fields}
\label{randsec}

We generated four families of random fields, with fixed seeds:
\begin{description}
\item[(I)] $D_0=f_1f_2\big((\log H)_y\partial_x-(\log H)_x\partial_y\big)$ with
$H=f_1^af_2^be^{g}$: elementary, with the polynomial inverse integrating factor
$f_1f_2$, so that Remark \ref{iifinV} already guarantees $f_1f_2\in V_{\deg f_1f_2}$;
\item[(G)] the field whose dual $1$-form is $d\big(f_1^{a+1}f_2^{b+1}h\big)/R$ with
$R=f_1^af_2^b$ and $a,b$ non-integral rationals: also elementary, with the first
integral $G=f_1^{a+1}f_2^{b+1}h$, the third invariant curve $h=0$ and the
polynomial inverse integrating factor $f_1f_2h$ of degree $d+1$;
\item[(L)] Bernoulli fields $s(x)\partial_x+(p(x)y+r(x)y^2)\partial_y$ with
$s\in\{x,\,x(x-1),\,x(x+2)\}$ and $\deg p\ge\deg s+1$, transformed by
$y\mapsto y-q(x)$ with $q$ a random quadratic: the integrating factor is
$R_0=\exp(P(x))\,\sigma(x)/\big(s(x)(y-q(x))^2\big)$ with $P$ a polynomial of
degree $2$ or $3$ and $\sigma$ a product of powers of the factors of $s$ (a factor
of $s$ cancels from $R_0$ when the residue of $p/s$ there is $1$, which happens
once, for the factor $x$ in L2; elsewhere ${\cal I}=s\,(y-q)$, and in L2
${\cal I}=(x+2)(y-q)$), and the
first integral is $E/(y-q)+\int (r/s)E\,dx$, $E=\exp\int(p/s)$; for each of the
six fields the Risch algorithm (SymPy's {\tt risch\_integrate}) proves the last
integral non-elementary. The argument of Example \ref{exBern} then applies
verbatim with $w=E/(y-q)$ and $G=\int(r/s)E\,dx$, so that $I_0=w+G$ and
$R_0=w^2/(s\,E)$: an elementary first integral would make $G$ algebraic over
$\C(x,E)$, hence elementary, against Risch. These fields are therefore
Liouvillian and not elementary;
\item[(P)] $D_0=h\,(F_y\partial_x-F_x\partial_y)+F(u\partial_x+v\partial_y)$
with $F=f_1f_2$, $f_1,f_2$ irreducible over $\mathbb{Q}$: they are invariant, and the field has presumably no
Darboux integrating factor (we have not verified this for each field).
\end{description}
On the random fields step 4 was run for $\dim V_m\le8$ with a time limit of
$60$--$120$ s, and up to three or four degrees beyond the first non-zero $V_m$ (on
the benchmarks of Section \ref{benchsec2} the limits were $\dim V_m\le16$ and
$300$ s, except for example 10, run at $m=5$ with $\dim V_5=18$). In every field
of family (L) the factors of $s$ divide $N_0=s(x)$, so the lines are visible
without any computation, as is the line $x$ of example 10; the one non-trivial
curve is the parabola $y=q(x)$. Tables
\ref{tabbench}--\ref{tabdich} were computed with the full $V_m$, without the
quotient by the trivial part.

\begin{table}[h]
\begin{center}
{\footnotesize
\begin{tabular}{|l|c|p{3.4cm}|p{5.9cm}|}
\hline
family & fields & associated polynomial & curves extracted \\
\hline
(I) & 6 ($d=3,5$) & $f_1f_2\in V_{\deg f_1f_2}$, 6 of 6 & both, 6 of 6, in 1--7 s \\
(G) & 6 ($d=3,4$) & $f_1f_2\in V_{\deg f_1f_2}$, 6 of 6 & both, 3 of 6 (degree 3, 0.7--7 s); step 4 timed out at 120 s on the others \\
(L) & 6 ($d=4$--$6$) & ${\cal I}\in V_m$ from $m=\deg{\cal I}+\deg P-1$ in 5 of 6, from $m=\deg{\cal I}+\deg P$ (the bound of Prop. \ref{expprop}) in L2 & the parabola $y=q(x)$ in 1 of 6 within the budget; with $\dim V_m=9$ and 400 s, in 2 more (4 s and 86 s), while the other 3 time out (the lines, factors of $N_0$, in 6 of 6) \\
(P) & 6 ($d=4$--$7$) & -- & both, 0 of 6 (one curve, of degree $\le2$, in 3) \\
\hline
\end{tabular} }
\end{center}
\caption{\footnotesize Random fields: membership of the associated polynomial
and extraction of the curves.}
\label{tabrand}
\end{table}

\noindent
In family (L) the associated polynomial appears one degree below the bound of
Proposition \ref{expprop} in five fields and at the bound in L2; the extraction
step is the bottleneck there, as in (G): on the three fields where the parabola
is not found, step 4 does not finish in 400 s at the degree where ${\cal I}$
first appears. In family (P) the first non-zero $V_m$ appears at
$m=d$, the first degree of the trivial part, and no planted curve of degree above
two was found. On fields of family (P), the method of \cite{SCoPe} -- which looks
for Darboux polynomials as such, not for the curves of an integrating factor --
returns both curves in twelve cases out of twelve \cite[Section 6.4]{SCoPe}.
Table \ref{tabdich} gives the quantities of Theorem \ref{thmA} for the invariant
curves of families (P), (G) and (I); see Remark \ref{dicho} for their reading.

\begin{table}[h]
{\begin{center} {\scriptsize
\setlength{\tabcolsep}{2.5pt}
\begin{tabular}{|c|c|c|c|c|c|c|c|c|c|}
\hline
field & $d$ & $c$ & $n$ & smooth & ${\rm len}(Z_{\rm aff}\cap C)$ & $\iota_C$ & $\lambda_C$ & $\ell_f$ (affine) & $\ell_f$ \\
\hline
(P)1 & 6 & 25 & 2; 3 & yes; no & 4; 7 & 8; -- & 4; 4 & 0; 3 & 4; 6 \\
(P)2 & 6 & 25 & 3; 2 & no; yes & 6; 6 & --; 6 & 6; 6 & 0; 0 & 6; 3 \\
(P)3 & 5 & 19 & 1; 3 & yes; no & 3; 6 & 3; -- & 3; 3 & 0; 3 & 2; 6 \\
(P)4 & 5 & 19 & 2; 2 & no; yes & 5; 4 & --; 6 & 5; 4 & 0; 0 & 4; 4 \\
(G)1 & 4 & 8 & 2; 2 & yes; yes & 5; 4 & 3; 4 & 0; 0 & 5; 4 & 6; 6 \\
(G)2 & 3 & 5 & 1; 2 & yes; yes & 3; 4 & 1; 2 & 0; 0 & 3; 4 & 3; 4 \\
(G)3 & 4 & 8 & 2; 2 & no; yes & 4; 3 & --; 5 & 0; 0 & 4; 3 & 6; 6 \\
(G)4 & 3 & 5 & 1; 2 & yes; yes & 3; 3 & 1; 3 & 0; 0 & 3; 3 & 3; 4 \\
(I)1 & 5 & 11 & 2; 2 & yes; yes & 3; 3 & 7; 7 & 0; 0 & 3; 3 & 7; 7 \\
(I)2 & 3 & 5 & 1; 2 & yes; yes & 2; 2 & 2; 4 & 0; 0 & 2; 2 & 3; 4 \\
(I)3 & 5 & 12 & 2; 2 & yes; yes & 4; 4 & 6; 6 & 0; 0 & 4; 4 & 8; 8 \\
\hline
\end{tabular} }
\end{center}}
\caption{\footnotesize The quantities of Theorem \ref{thmA} for the two invariant
curves $f_1;f_2$ of the random fields (P)1--4, (G)1--4 and (I)1--3; $c$ is the
length of $Z'$. For smooth curves
$\iota_C=n(d+2-n)-{\rm len}(Z_{\rm aff}\cap C)$; ``smooth'' refers to the
projective closure; $\ell_f$ is the projective absorbed length
${\rm len}(Z'\cap C)$, computed in {\sc Singular}. The values of $\iota_C$ were
also computed directly, as the part of ${\rm Sing}({\cal F})\cap C$ supported on
$L_\infty$, and agree; on all $22$ curves, singular ones included, the affine
part of ${\rm Sing}({\cal F})\cap C$ equals $\dim{\cal O}/(N_0,M_0,f)$ as in
Lemma \ref{loclemma}, and the identity of Theorem \ref{thmA} holds on the $17$
smooth curves and fails by exactly one on the $5$ singular ones.}
\label{tabdich}
\end{table}

\begin{table}[h]
{\begin{center} {\scriptsize
\begin{tabular}{|c|c|c|c|c|c|}
\hline
field & $d$ & $c$ & $c_{\rm aff}={\rm len}(Z'_{\rm aff})$ & ${\rm len}(Z_{\rm aff})$ off $f_1f_2=0$ & ${\rm len}(Z'_{\rm aff})$ off $f_1f_2=0$ \\
\hline
(P)1 & 6 & 25 & 17 & 14 & 14 \\
(P)2 & 6 & 25 & 14 & 14 & 14 \\
(P)3 & 5 & 19 & 13 & 10 & 10 \\
(P)4 & 5 & 19 & 11 & 11 & 11 \\
(G)1 & 4 & 8 & 6 & 5 & 0 \\
(G)2 & 3 & 5 & 5 & 4 & 0 \\
(G)3 & 4 & 8 & 5 & 3 & 0 \\
(G)4 & 3 & 5 & 4 & 3 & 0 \\
(I)1 & 5 & 11 & 3 & 9 & 0 \\
(I)2 & 3 & 5 & 2 & 2 & 0 \\
(I)3 & 5 & 12 & 4 & 10 & 0 \\
\hline
\end{tabular} }
\end{center}}
\caption{\footnotesize Corollary \ref{corsupp} on the random fields of Table
\ref{tabdich}: the part of $Z$ and of $Z'$ off the two invariant curves, computed in
{\sc Singular} by saturation with respect to $f_1f_2$. On (I) and (G) the curves
$f_1,f_2$ are those of the integrating factor; on (P) no integrating factor is
known. A pointwise check in SymPy confirms that $T$ vanishes at every affine
singular point off the curves on (I) and (G), all of them simple, and at none on (P).}
\label{tabsupp}
\end{table}

\subsection{Comparison with the algorithm of Ch\`eze and Combot}
\label{chcosec}

The algorithm of \cite{ChCo} computes a rational, Darbouxian, Liouvillian or
Riccati first integral whose representation has degree below a given bound $N$,
by a generalised extactic built on a power series solution; it is complete for
that bound and has arithmetic complexity $\tilde O(N^{\omega+1})$. We ran the
authors' Maple code, unchanged, in the same Maple 17 session as our steps 1--3,
giving it the class of the first integral (an advantage, since the class is not
known in advance), with the initial point fixed at $(1,2)$, and raising $N$ until
a first integral was returned; runs were stopped by hand when the time per value
of $N$ became large.

\begin{table}[h]
\begin{center}
{\scriptsize
\begin{tabular}{|c|c|l|c|l|}
\hline
Ex. & class & \cite{ChCo}: $N$ reached, cumulative time & $N$ needed & this paper \\
\hline
0 & Darbouxian & found at $N=9$, 20 s & 9 & all curves, 0.4 s \\
1 & Liouvillian & stopped at $N=11$ (1170 s) & 13 & all curves, 0.3 s \\
3 & Liouvillian & stopped at $N=8$ (696 s) & 29 & all curves, 8.0 s \\
5 & Darbouxian & stopped at $N=10$ (329 s) & $\le16$ & two of three, 3.7 s (third: step 4) \\
7 & Darbouxian & found at $N=6$, 0.6 s & 6 & one of two (second: step 4, 110 s) \\
8 & rational & found at $N=4$, 0.1 s & 4 & two of three (pencil: step 4, 10 s) \\
9 & rational & stopped at $N=16$ (472 s) & 18 & the curve of $R_0$, 0.4 s \\
10 & rational & found at $N=12$, 5.0 s & 12 & quartics by step 4 (2.1 s) \\
11 & Liouvillian & found at $N=7$, 35 s & 7 & no curve to find \\
\hline
\end{tabular} }
\end{center}
\caption{\footnotesize The algorithm of \cite{ChCo} and the procedure of Section
\ref{procsec} on the benchmarks.}
\label{tabchco}
\end{table}

\noindent
In Table \ref{tabchco} the column ``$N$ needed'' is our estimate of the degree
bound that \cite{ChCo} requires, computed from the known integrating factors and
first integrals: for examples 1 and 3, the degree of $\partial_y\log(R_0N_0)$
(unique, if these fields have no Darboux first integral); for example 5, the
degree of $\partial_yI_0$ for the first integral $I_0$ of Remark \ref{whySCoPe},
an upper bound, so that with the stop at $N=10$ only $11\le N\le16$ is known; for
the rational examples, the degree of the rational first integral. The value
depends on the normalisation: for example 3, $\partial_x\log(R_0N_0)$ and
$\partial_y\log(R_0M_0)$ have degrees $28$ and $31$ instead of $29$. The runs on
examples 1, 3, 5 and 9 were stopped below these values. The two
methods are complementary and return different objects. That of \cite{ChCo}
returns the first integral itself, is complete for each $N$, and is fast when the
required $N$ is small (examples 7, 8, 10, 11). Ours returns invariant curves,
from which the integrating factor follows by linear algebra, and is fast where
the curves of the integrating factor appear in $V_m$ for $m$ well below the
degree of the representation (examples 1, 3, 5, 9), by the mechanism of Section
\ref{abssec}.

\section{Conclusion}
\label{conclu}

The linear relation $M_0N_1-M_1N_0={\cal I}\,\dv(D_0)$ of \cite{Nosjde2021} was
introduced as a device to reduce the size of a quadratic system at the degree
of the associated polynomial. Taken degree by degree and on its own, it is the
space of curves through a zero-dimensional scheme attached to the field -- the
complete intersection of its homogenised components, residual to the divergence
-- and its dimension is a Hilbert function (Theorem \ref{thmres}). The curves of
a Darboux integrating factor contain that scheme (Proposition \ref{prodprop}),
and with an exponential factor they do so with a delay bounded by the degree of
its numerator (Proposition \ref{expprop}); on the six certified non-elementary
fields of family (L) the delay observed is one less than that bound in five and
equal to it in one. How much of
the scheme an invariant curve absorbs is measured by an identity
(Theorem \ref{thmA}), obtained from an index formula of Brunella, in which the
singular points of zero divergence on the curve and the points at infinity are
the two corrections; Proposition \ref{propB} says where the curves of an
integrating factor can carry such points. Together they give a procedure that
uses linear algebra in increasing degree, followed by an extraction step and
exact certification.

We stress what this does and does not explain. The membership results are
statements about integrating factors and need no assumption on the field. The
identity of Theorem \ref{thmA} describes the length $\ell_f$ absorbed by an
invariant curve; it does not explain the difference observed between integrable
and non-integrable random fields (Remark \ref{dicho}). On our data $\ell_f$ is of
the same order on both kinds of field, and what separates them is the length $c$
of $Z'$: $c-\ell_f$ is $1$--$4$ on the integrable families and $13$--$22$ on
family (P), where nothing appears in $V_m$ below the trivial part. Corollary
\ref{corsupp} explains the affine part of this difference: with a Darboux
integrating factor, $Z'_{\rm aff}$ lies on the curves of the integrating factor,
and the singular points off them, which carry most of the length of $Z_{\rm aff}$,
leave nothing in $Z'$; on family (P) they remain in $Z'$ in full. The part of $c$
at infinity is not explained, and is the main open question left by this work.
For logarithmic fields Theorem \ref{recthm} goes further and predicts the first
non-zero $V_m$ exactly; extending it to curves that meet at infinity, where the
affine count of its proof is lost, is a natural next step.

Three further points. First, the procedure is not a general method for Darboux
polynomials: it is aimed at the curves of a Darboux integrating factor, and on our
presumably non-integrable random fields it finds little; for general Darboux
polynomials the prescription of the cofactor \cite{SCoPe} is the appropriate
tool, and the two are complementary. Second, it is complementary as well to the
extactic algorithm of \cite{ChCo}, which is complete for a given degree bound, has
a proven complexity and returns the first integral, and is fast when that bound
is small; ours is a semi-algorithm, fast where the curves appear well below the
degree $N$ of the representation, which on our benchmarks ranges from at least
$11$ to about $29$. Third, the associated polynomial satisfies two cofactor prescriptions
(Section \ref{cofD0}), and the one with respect to $D_0$ shows that the linear
Prelle--Singer method cannot reach it in the non-elementary case.

Several questions remain open: the extension of Theorem \ref{thmA} to singular
curves, where ${\rm len}_p(Z\cap C)$ and Brunella's index may differ (Remark
\ref{abscount}); a bound for $\iota_C$ when the curve meets the line at infinity
non-transversally or at degenerate singular points, as on most of our examples;
a bound for the part of $Z'$ at infinity on integrable fields; and the cost of the extraction step, which grows
with $\dim V_m$ and is the bottleneck on families (G) and (L) -- the face
equations of \cite{SCoPe}, which fix the boundary coefficients of the cofactor,
apply verbatim inside $V_m$ and should reduce it considerably.

\appendix
\section{The condition in commutator form}
\label{frobsec}

The condition of Proposition \ref{IisIIFofD1} was obtained from the closedness
of a $1$-form. It has a second, intrinsic derivation, which we record because it
explains what the condition {\em is} and because it answers a question that
arises naturally: the derivations annihilating $z/R_0$ are closed under the Lie
bracket, so $\tilde{D_0}$ and $D_1$ generate a whole tower
$[\tilde{D_0},D_1]$, $[\tilde{D_0},[\tilde{D_0},D_1]],\dots$ of such
derivations. One would like to know whether the tower carries information.

\begin{prop}
\label{frobprop}
Let $T \equiv \dv(D_0)$ and $\tilde{D_0} \equiv D_0-zT\,\partial_z$. Then
\begin{equation}
\label{frobdet}
\det\big(\tilde{D_0},\,D_1,\,[\tilde{D_0},D_1]\big)
\;=\; -\,z\,T^2\,\big(\,{\cal I}\,\dv(D_1)-D_1({\cal I})\,\big),
\end{equation}
the determinant being that of the $3\times3$ matrix of the coefficients of the
three derivations in the basis $\partial_x,\partial_y,\partial_z$.
\end{prop}

\noindent
{\bf Proof:} Since $N_1,M_1,N_0,M_0$ and $T$ are free of $z$,
$$
[\tilde{D_0},D_1] \;=\; \big(D_0(N_1)-D_1(N_0)\big)\partial_x
+\big(D_0(M_1)-D_1(M_0)\big)\partial_y + z\,D_1(T)\,\partial_z .
$$
Writing $\Delta \equiv M_0N_1-M_1N_0={\cal I}T$ and expanding the determinant along
the third column,
$$
\det \;=\; -z\Big[\,T\big(N_1c_2-M_1c_1\big)+\Delta\,D_1(T)\,\Big],
\qquad
\begin{array}{l}
c_1=D_0(N_1)-D_1(N_0),\\
c_2=D_0(M_1)-D_1(M_0).
\end{array}
$$
Now $\Delta\,D_1(T)=D_1(\Delta)-T\,D_1({\cal I})$, and substituting
$D_1(\Delta)=D_1(M_0)N_1+M_0D_1(N_1)-D_1(M_1)N_0-M_1D_1(N_0)$ the terms
$N_1D_1(M_0)$ and $M_1D_1(N_0)$ cancel, leaving
$$
\begin{array}{l}
T\big(N_1c_2-M_1c_1\big)+\Delta D_1(T)\\[2pt]
\quad= T\Big[N_1D_0(M_1)-N_0D_1(M_1)-M_1D_0(N_1)+M_0D_1(N_1)\Big]-T^2D_1({\cal I}).
\end{array}
$$
Finally $N_1D_0(M_1)-N_0D_1(M_1)=\Delta\,M_{1y}$ and
$M_0D_1(N_1)-M_1D_0(N_1)=\Delta\,N_{1x}$, because in each pair the terms in
$M_{1x}$, respectively $N_{1y}$, cancel; the bracket is therefore
$\Delta\,\dv(D_1)={\cal I}T\,\dv(D_1)$. $\,\,\,\Box$

\begin{cor}
\label{frobcor}
The plane field spanned by $\tilde{D_0}$ and $D_1$ is involutive if and only if
$D_1({\cal I})=\dv(D_1)\,{\cal I}$. The condition of Proposition
\ref{IisIIFofD1} is thus the Frobenius integrability of the $2$-plane field
annihilating $z/R_0$, and the linear elimination alone does not imply it.
\end{cor}

\begin{obs}
\label{towerrem}
The tower stops at the first step. The derivations annihilating $z/R_0$ form a
Lie algebra which is, at a generic point, a module of rank two: three of them
are always dependent. Hence once (\ref{frobdet}) vanishes the distribution is
involutive and every iterated bracket
$[\tilde{D_0},[\tilde{D_0},D_1]],\dots$ lies in the span of $\tilde{D_0}$ and
$D_1$ by construction, contributing no equation; and before it vanishes, the
single determinant (\ref{frobdet}) already is the whole obstruction. The tower
is therefore a second derivation of the condition, not a source of new ones;
this shows that the condition is intrinsic and not an artefact of the $1$-form
bookkeeping.
\end{obs}

\begin{obs}
\label{nocalI}
There is nevertheless a practical gain. The vanishing of (\ref{frobdet}) may be
written without ${\cal I}$ at all:
\begin{equation}
\label{frobnoI}
T\Big(N_1\big[D_0(M_1)-D_1(M_0)\big]-M_1\big[D_0(N_1)-D_1(N_0)\big]\Big)
\;+\;\big(M_0N_1-M_1N_0\big)\,D_1(T) \;=\; 0 ,
\end{equation}
a single polynomial identity in the unknowns $N_1,M_1$ alone. Imposed alongside
the linear elimination it needs neither the quotient ${\cal I}=\Delta/T$ nor a prior
check that $T$ divides $\Delta$, which is convenient when both are being determined
by undetermined coefficients.
\end{obs}

\begin{exem}
\label{exfrob}
The two conditions in action. Take the field of Section 2.3 of
\cite{Nosjde2021}, of degree $d=7$, with integrating factor
$R_0=y\,(x-y^3)^{-2}(xy^2-1)^{-1}$. Its first integral
$I_0=x/(x-y^3)-\log(xy^2-1)$ is elementary (Remark \ref{whySCoPe}), and
$e^{I_0}$ is a Darboux first integral, so Proposition \ref{uniqprop} does not
apply and $R_0$ is not unique. Here
$$
{\cal I}=y\,(x-y^3)(xy^2-1), \qquad
D_1=\big(x^2y^2-7xy^5+x+5y^3\big)\partial_x-y\big(3xy^2-y^5-2\big)\partial_y ,
$$
of degrees $7$, $6$ and $6$. One other Darboux integrating factor fits the same
degrees: in $R_0e^{-I_0}=y\,e^{-x/(x-y^3)}(x-y^3)^{-2}$ the curve $xy^2-1$
cancels, and Lemma \ref{Idenom} gives
$$
{\cal I}'=y\,(x-y^3)^2, \qquad
D_1'=\big(5y^6-xy^3-x^2\big)\partial_x+y\big(3y^3-2x\big)\partial_y ,
$$
again of degrees $7$, $6$ and $6$. Taking undetermined coefficients at exactly those
degrees -- $92$ unknowns -- the linear elimination
$M_0N_1-M_1N_0={\cal I}\,\dv(D_0)$ is $85$ linear equations and leaves a
solution space of dimension {\bf 15}. Imposing in addition
$D_1({\cal I})=\dv(D_1){\cal I}$, which on that space is $74$ quadratic
equations in $15$ parameters, the tangent space at the true solution is
two-dimensional, spanned by directions $u_0,u_1$ on which every one of the $74$
quadratic forms restricts to a multiple of $(\lambda_0+\lambda_1)^2$, whose zero
locus is the scaling direction $\lambda_0=-\lambda_1$. A tangent computation
alone cannot settle the local dimension, since a branch could leave the tangent
plane at second order; but here the whole solution set can be computed. A
decomposition into minimal associated primes in {\sc Singular} shows that it is
exactly the union of two lines through the origin, spanned by $(N_1,M_1,{\cal I})$
and by $(N_1',M_1',{\cal I}')$. So $15\to1$ near the true solution, and the only
other solution at these degrees is the one coming from the second integrating
factor -- two non-proportional primitive solutions, which by Remark
\ref{stopping} certify the Darboux first integral $e^{I_0}$.

The same experiment on the field of example 7 of \cite{Nosjde2021} ($d=6$,
$R_0=x^{-2}(x^4y^2-2x^3y+x^2+3)^{-1}$, again rational and hence with an
elementary first integral) shows the other effect of a non-unique integrating
factor. Over $\C$ the curve factors as $(x^2y-x+i\sqrt3)(x^2y-x-i\sqrt3)$, and
$R'=x^{-2}(x^2y-x-i\sqrt3)^{-2}e^{2\sqrt3\,i/x}$ is also an integrating factor,
with
$$
D_1'=-x^4\partial_x+\big(3x^3y+i\sqrt3\,x^2y-2x^2-2i\sqrt3\,x+3\big)\partial_y,
\qquad {\cal I}'=-\tfrac12\,x^2\big(x^2y-x-i\sqrt3\big),
$$
of degrees $4$, $4$ and $5$, and so is its complex conjugate. By Remark
\ref{stopping} the multiples $(hD_1',h{\cal I}')$ with $\deg h\le2$, and their
conjugates, solve the complete system at the degrees $(7,6,6)$ used above:
the solution set contains two conjugate linear spaces of dimension $6$ of
non-primitive solutions, and the family does not reduce to a line globally.
Near the true solution the picture is the same as before: the ansatz starts from
$92$ unknowns and $69$ linear equations, leaves a solution space of dimension
{\bf 25}, and the $73$ quadratic equations restrict on the two-dimensional
tangent space to multiples of $\lambda_0^2$, vanishing only in the scaling
direction. Here the second-order condition for a branch leaving the scaling line
fails: with $Q$ the map given by the $73$ quadratic forms, $J$ its Jacobian at the
true solution and $v$ a tangent direction other than the scaling,
$Q(v)\notin{\rm Im}(J)$ ($J$ has rank $23$, and $[\,J\,|\,Q(v)\,]$ rank
$24$). A linear form $\ell$ vanishing on ${\rm Im}(J)$ with $\ell(Q(v))\ne0$
gives the equation $\ell\circ Q$, which has no linear part at the true solution
and, restricted to the tangent space, vanishes only on the scaling line; so
the tangent cone is the scaling line and the local dimension is one:
$25\to1$ near the true solution. (The same test confirms example 0: rank $13$
against $14$.) Example 3, the one
benchmark $SCoPe$ does not close with its default thresholds, is the most instructive: there
$(\deg{\cal I},\deg N_1,\deg M_1)=(14,13,13)$, the ansatz carries $330$
unknowns, the elimination leaves a family of dimension {\bf 26}, and the $239$
quadratic equations reduce the tangent space at the true solution to a single
direction, which is the scaling itself, so that the solution set has local
dimension one there -- $26 \to 1$, obtained without invoking
the spectral conditions at any point, and therefore untouched by the obstruction
$\mu<k$ of \cite[Corollary~4.4]{SCoPe} that blocks $SCoPe$ on that field. We stress
what this does and does not show: the two conditions {\em determine} the answer
there, but the experiment uses the correct degrees and linearises at the known
solution, so turning it into a procedure still requires solving the quadratic
system blind. The three tangent computations
are reproduced by a short Maple procedure distributed with the code, which
rebuilds the ansatz, the elimination and the quadratic system from $D_0$ and the
known $(N_1,M_1,{\cal I})$ alone, and verifies both conditions on the data
before measuring anything; the decompositions and the other integrating factors
are checked by a SymPy and {\sc Singular} script, also distributed with the code. In all three fields the linear
elimination alone is far from determining anything, and the second condition
supplies the rest at the stated degrees near the true solution, as Remark
\ref{completeness} leads one to expect: provably in examples 0, 3 and 7, and in
example 0 for the whole solution set, up to the solution coming from the second
integrating factor. Away from the true solution, the other integrating factors
of examples 0 and 7 show what Remark \ref{stopping} says in general: when the
first integral is Darbouxian, other primitive solutions, and multiples of
solutions of lower degree, can share the degrees of the ansatz. For example 3
the local result is also what Proposition \ref{uniqprop} predicts if that field
has no Darboux first integral.
\end{exem}

\section*{Declarations}

\noindent
{\bf Data and code availability.} The SymPy and Maple~17 implementations of
the procedure of Section \ref{procsec}, the {\sc Singular} scripts for the
lengths of Table \ref{tablen} and for the extraction step, the drivers of the
random experiments and of the comparison with \cite{ChCo}, and the logs of all
runs are provided as ancillary files with the arXiv version of this paper
(folder {\tt anc/}). The code of \cite{ChCo} was taken from its authors' web
page and used unchanged; it is not redistributed. No other data were used.

\medskip\noindent
{\bf Declaration of competing interest.} The authors declare that they have no
known competing financial interests or personal relationships that could have
appeared to influence the work reported in this paper.

\medskip\noindent
{\bf Use of AI tools in the research.} Two AI assistants were used in this
work. Claude (Anthropic) was used in working sessions to propose and check
constructions and proofs, to write the SymPy, Maple and {\sc Singular} scripts
used for the computations and for their independent verification, and to act
as an internal referee of successive drafts; while preparing a study guide to
\cite{Nosjde2021} it also found the second integrating factors of Example
\ref{exfrob} and computed the decompositions reported there. Cody, an assistant based on a GPT
model, was used for an independent critical reading of a previous version; it
suggested Lemma \ref{fixedlemma} and Theorem \ref{recthm} with their proofs, the
connection with the Kupka scheme \cite{MMQ}, and corrections to Remarks
\ref{darbvselem} and \ref{stopping} and to Example \ref{exfrob}. Every statement
and proof was checked by the authors, and the computations of Section
\ref{expsec} were reproduced by two independent implementations. The AI
systems are not authors.

\medskip\noindent
{\bf Declaration of generative AI and AI-assisted technologies in the manuscript
preparation process.} During the preparation of this work the authors used
Claude (Anthropic) in order to draft parts of the text and to improve its
language. After using this tool, the authors reviewed and edited the content as
needed and take full responsibility for the content of the published article.


\begin{thebibliography}{25}
\bibitem{Dar}
G. Darboux,
{\it M\'emoire sur les \'equations diff\'erentielles alg\'ebriques du premier ordre et du premier
degr\'e (M\'elanges)},
Bull. Sci. Math. 2\`eme s\'erie {\bf 2}, 60-96, 123-144, 151-200 (1878).

\bibitem{CLPW}
C. Christopher, J. Llibre, C. Pantazi and S. Walcher,
{\it On planar polynomial vector fields with elementary first integrals},
J. Differential Equations {\bf 267}, 4572--4588 (2019), doi:10.1016/j.jde.2019.05.007.

\bibitem{MMQ}
C. Massri, A. Molinuevo and F. Quallbrunn,
{\it The Kupka scheme and unfoldings},
Asian J. Math. {\bf 22} (2018), no.~6, doi:10.4310/AJM.2018.v22.n6.a3;
arXiv:1509.07231.

\bibitem{PrSi}
M. Prelle and M. Singer,
{\it Elementary first integrals of differential equations},
Trans. Amer. Math. Soc., {\bf 279}, 215-229 (1983).

\bibitem{Sin}
M. Singer,
{\it Liouvillian first integrals of differential equations},
Trans. Amer. Math. Soc., {\bf 333}, 673-688 (1992).

\bibitem{Chr}
C. Christopher,
{\it Liouvillian first integrals of second order polynomial differential equations},
Electron. J. Differential Equations, {\bf 49}, 7 pp. (1999).

\bibitem{Nosjpa2002-2}
L.G.S. Duarte, S.E.S. Duarte and L.A.C.P. da Mota,
{\it Analysing the structure of the integrating factors for first order ordinary
differential equations with Liouvillian functions in the solution},
J. Phys. A: Math. Gen., {\bf 35}, 1001-1006 (2002).

\bibitem{Nosjde2021}
L.G.S. Duarte and L.A.C.P. da Mota,
{\it An efficient method for computing Liouvillian first integrals of planar
polynomial vector fields},
J. Differential Equations, {\bf 300}, 356-385 (2021).

\bibitem{Zha}
X. Zhang,
{\it Liouvillian integrability of polynomial differential systems},
Trans. Amer. Math. Soc. {\bf 368}, 607-620 (2016).

\bibitem{LPS}
L.G.S. Duarte, L.A.C.P. da Mota and H.S. Ferreira,
{\it A linear Prelle--Singer method for Darboux products and Jacobi
multipliers}, arXiv:2405.07912, revised version (2026).

\bibitem{SCoPe}
L.G.S. Duarte, I.M. Fagundes, S. Martins and L.A.C.P. da Mota,
{\it Prescribing the cofactor: computing Darboux polynomials of planar
polynomial vector fields from local data at the singularities}, arXiv:2612.09890 (2026).


\bibitem{ChezeSparse}
G. Ch\`eze,
{\it Darboux theory of integrability in the sparse case},
J. Differential Equations, {\bf 257}, 601--609 (2014).

\bibitem{ChCo}
G. Ch\`eze and T. Combot,
{\it Symbolic computations of first integrals for polynomial vector fields},
Found. Comput. Math., {\bf 20}, 681--752 (2020).

\bibitem{BCCW}
A. Bostan, G. Ch\`eze, T. Cluzeau and J.-A. Weil,
{\it Efficient algorithms for computing rational first integrals and Darboux
polynomials of planar polynomial vector fields},
Math. Comp., {\bf 85}, 1393--1425 (2016).

\bibitem{GaGr}
I.A. Garc\'{\i}a and M. Grau,
{\it A survey on the inverse integrating factor},
Qual. Theory Dyn. Syst., {\bf 9}, 115--166 (2010).

\bibitem{Per}
J.V. Pereira,
{\it Vector fields, invariant varieties and linear systems},
Ann. Inst. Fourier (Grenoble), {\bf 51}, 1385--1405 (2001).

\bibitem{CLP}
C. Christopher, J. Llibre and J.V. Pereira,
{\it Multiplicity of invariant algebraic curves in polynomial vector fields},
Pacific J. Math., {\bf 229}, 63--117 (2007).

\bibitem{CeLN}
D. Cerveau and A. Lins Neto,
{\it Holomorphic foliations in ${\rm CP}(2)$ having an invariant algebraic curve},
Ann. Inst. Fourier (Grenoble), {\bf 41}, 883--903 (1991).

\bibitem{Sing}
W. Decker, G.-M. Greuel, G. Pfister and H. Sch\"onemann,
{\it Singular} -- a computer algebra system for polynomial computations,
version 4.3.2, https://www.singular.uni-kl.de.


\bibitem{Bru}
M. Brunella,
{\it Birational Geometry of Foliations},
IMPA Monographs {\bf 1}, Springer (2015); first edition IMPA, Rio de Janeiro (2000).

\bibitem{EGH}
D. Eisenbud, M. Green and J. Harris,
{\it Cayley--Bacharach theorems and conjectures},
Bull. Amer. Math. Soc. (N.S.), {\bf 33}, 295--324 (1996).


\bibitem{CGGL}
J. Chavarriga, H. Giacomini, J. Gin\'e and J. Llibre,
{\it Darboux integrability and the inverse integrating factor},
J. Differential Equations, {\bf 194}, 116--139 (2003).

\end{thebibliography}
\end{document}